\documentclass[11pt]{article}
\usepackage[a4paper,margin=2.5cm]{geometry}
\usepackage[utf8]{inputenc}
\usepackage[T1]{fontenc}
\usepackage{amsmath,amssymb,amsthm}
\usepackage{graphicx,booktabs,enumitem}
\usepackage{placeins}
\usepackage[hidelinks]{hyperref}

\numberwithin{equation}{section}
\newtheorem{theorem}{Theorem}[section]
\newtheorem{proposition}[theorem]{Proposition}
\newtheorem{lemma}[theorem]{Lemma}
\newtheorem{corollary}[theorem]{Corollary}
\theoremstyle{definition}
\newtheorem{definition}[theorem]{Definition}
\newtheorem{assumption}[theorem]{Assumption}
\theoremstyle{remark}
\newtheorem{remark}[theorem]{Remark}

\newcommand{\R}{\mathbb{R}}
\newcommand{\E}{\mathbb{E}}
\newcommand{\PP}{\mathbb{P}}
\newcommand{\DD}{\mathbb{D}}
\newcommand{\W}{\mathbb{W}}
\newcommand{\cN}{\mathcal{N}}
\newcommand{\cO}{\mathcal{O}}
\newcommand{\cY}{\mathcal{Y}}
\newcommand{\cX}{\mathcal{X}}
\newcommand{\cR}{\mathcal{R}}
\newcommand{\cL}{\mathcal{L}}
\newcommand{\cH}{\mathcal{H}}
\newcommand{\Id}{\mathrm{Id}}
\newcommand{\tr}{\operatorname{tr}}
\newcommand{\HS}{\mathrm{HS}}

\title{When can an optimal control be learned from noisy data?\\ A dichotomy for parabolic equations with an unknown potential}
\author{Mifiamba Soma$^{1,2}$,\quad Elis\'ee Gouba$^{2}$,\quad Somdouda Sawadogo$^{3,2}$\\[2mm]
\small $^1$D\'epartement de Math\'ematiques, Universit\'e Thomas SANKARA, Centre Universitaire de Tenkodogo,\\
\small 12 BP 417 Ouagadougou 12, Burkina Faso\\
\small $^2$Laboratoire d'Analyse Num\'erique, d'Informatique et de Biomath\'ematiques (LANIBIO),\\
\small Universit\'e Joseph KI-ZERBO, Ouagadougou, Burkina Faso\\
\small $^3$D\'epartement de Math\'ematiques, Institut des Sciences et Technologie, \'Ecole Normale Sup\'erieure,\\
\small 01 BP 1757 Ouagadougou 01, Burkina Faso\\
\small \texttt{mifiambasoma@yahoo.fr}, \texttt{elgouba@yahoo.fr}, \texttt{sawasom@yahoo.fr}}
\date{}

\begin{document}
\maketitle

\begin{abstract}
We consider the optimal control of a parabolic equation whose potential is an unknown function, observed only through noisy measurements of an experiment. We ask whether the optimal control can be learned at the parametric rate, that is with an excess cost of order $\varepsilon^2$ for a noise level $\varepsilon$, although the potential itself cannot be estimated at this rate. We introduce a learnability number $\cN(a_0)\in[0,\infty]$ and prove that the local minimax excess cost is $\frac{\varepsilon^2}{2}\cN(a_0)$ at first order, for every method that maps the data to a control. The number is finite exactly when the sensitivity of the control factors through the experiment with a Hilbert--Schmidt operator. We show that this holds for finitely many actuators with full observation, and fails for a control distributed in the whole domain in an explicit model, where we also give the slower rate. We prove that $\cN(a_0)$ is the smallest trace of a weight for which an observability inequality holds for the linearized experiment: learning a control is dual to observing, in the spirit of the Hilbert Uniqueness Method. A short full field observation window is enough for finitely many actuators, and in a one-dimensional model any observation region is enough, although the potential is then not stably identifiable. Thus the identifiability of the model is not the right criterion for learning a control: what matters is the information in the directions to which the control is sensitive. Numerical tests in one and two space dimensions illustrate the dichotomy, the role of the observation region and an implementable policy.
\end{abstract}


\section{Introduction}

In the optimal control of a diffusion process, the coefficients of the model are often unknown and must be inferred from data. A typical case is a reaction or absorption coefficient $a(x)$, which is a function and not a finite set of numbers. The inverse problem of recovering such a coefficient from noisy measurements of the state is ill-posed: in the usual settings, no method can estimate it at the rate $\varepsilon$ of the noise \cite{b19,b17}. This raises a natural question for control theory:
\begin{quote}
\emph{Can the optimal control be learned at the parametric rate, even when the coefficient that defines it cannot?}
\end{quote}
The question is not about a particular algorithm. It asks whether the data contain enough information about the control. If the answer is positive, one can control a system well without knowing it well. If it is negative, the ill-posedness of the inverse problem is transmitted to the control.

In this paper we answer this question for the heat equation with an unknown potential $a$, a quadratic tracking cost and Gaussian white noise measurements of an experiment. Our main results are the following.

\begin{enumerate}
\item We introduce a \emph{learnability number} $\cN(a_0)\in[0,\infty]$, defined as the supremum over finite dimensional families of potentials of the constant that governs the parametric case. We prove that, for every policy, the local minimax excess cost around $a_0$ is $\frac{\varepsilon^2}{2}\cN(a_0)$ at first order, and that a one-step policy attains this value when $\cN(a_0)<\infty$ (Theorem~\ref{t:main}). Hence the control is learnable at the rate $\varepsilon^2$ if and only if $\cN(a_0)<\infty$, with an exact constant.
\item We characterize the finiteness of $\cN(a_0)$: it holds if and only if $K=L^*\DD$ with $L$ Hilbert--Schmidt, where $\DD$ is the linearized experiment and $K$ the weighted sensitivity of the optimal control (Proposition~\ref{p:factor}). This is a range condition, of the type that governs efficient estimation of functionals in statistical inverse problems \cite{b18,b16}, written here for the solution of a control problem.
\item We prove a duality between learning and observability: $\cN(a_0)$ is the smallest trace of a nonnegative weight $Q$ such that $\|Kh\|^2\le\langle Q\DD h,\DD h\rangle$ for all perturbations $h$ of the potential (Theorem~\ref{t:dual}). This is the analogue, for learning, of the Hilbert Uniqueness Method of Lions \cite{b12}, where controllability is equivalent to an observability inequality. As a consequence, a stability estimate of the experiment in a weak norm, of the type given by Carleman estimates, gives learnability for controls with a Hilbert--Schmidt sensitivity (Theorem~\ref{t:carl}).
\item For finitely many actuators and full field measurements, we prove that $\cN(a_0)<\infty$ (Theorem~\ref{t:act}), and a full field observation during a short window of half length $\delta$ is enough, with $\cN(a_0)\le C\delta^{-3}$, whatever the other measurements (Theorem~\ref{t:window}). The optimal control is then learned at the parametric rate, although the potential is an unknown function.
\item For a control distributed in the whole domain, in an explicit model where all operators are diagonal in the eigenbasis of the Neumann Laplacian, we compute $\cN(a_0)$ in closed form and prove that it is infinite as soon as the optimal control is not zero (Theorem~\ref{t:dist}). Each eigenmode then brings the same price $\gamma_\infty>0$, given by an explicit formula.
\item For a partial observation on any open set $\omega_o$, without full field window, we prove in a one-dimensional model that $\cN(a_0)<\infty$, while the linearized experiment is compact, so that the potential cannot be stably identified (Theorem~\ref{t:partial} and Corollary~\ref{c:partial}). The control only needs the stable part of the information, which is obtained by a moment method for real exponentials, the tool of the null controllability of one-dimensional parabolic equations.
\item In the same explicit model, we compute the minimax rate of the linearized problem when $\cN(a_0)=\infty$: it is $\varepsilon^{2-d/(2+2\sigma)}$ for potentials of smoothness $\sigma$, much faster than the rate of the potential itself (Proposition~\ref{p:rate}).
\end{enumerate}

These results support a simple principle: \emph{the identifiability of the model is not the right criterion for learning a control; the right criterion is the amount of information in the directions to which the control is sensitive.} We call this information control-relevant. The message is that \emph{learnability is decided by the actuators and by the observation, not by the unknown}, and that \emph{learning a control is dual to observing it}. A finite number of actuators only needs a Hilbert--Schmidt amount of information about the potential, and this information is available at the parametric rate. A distributed control feels infinitely many directions of the potential with a comparable weight, and the data cannot provide all of them at this rate.

\subsection{Related work and what is new}

For finite dimensional linear systems, the sample complexity of learning a linear quadratic regulator was studied in \cite{b2,b15}, and lower bounds valid for every learning algorithm were obtained in \cite{b11} with the van Trees inequality \cite{b7}. There, the parameter is finite dimensional and the question of learnability at the parametric rate does not arise. For partial differential equations, the statistical estimation of coefficients is studied in \cite{b19,b17}. Nickl and Paternain \cite{b18} showed that efficient estimation of a functional of the unknown is possible if and only if a range condition on the adjoint of the linearized forward map holds, and that this condition may fail; see also \cite{b16}. Efficiency for differentiable functionals goes back to van der Vaart \cite{b21}, and one-step estimation of Hilbert-valued parameters, with an efficient influence function, is studied by Luedtke and Chung \cite{b14}. In this light, the abstract factorization of Proposition~\ref{p:factor} is not new in itself: it is an elementary Gaussian version of known efficiency conditions. What is new is the following. (i) The factorization appears as the exact criterion for the minimax learnability of the optimal control of a partial differential equation, with a lower bound valid for every policy that maps the data to a control, and with the loss given by the control problem itself, through the operator $H_a$ (Theorem~\ref{t:main}). (ii) The criterion is decided for a control problem: it holds for finitely many actuators with full observation, and fails for a distributed control (Theorems~\ref{t:act} and~\ref{t:dist}), with an explicit slower rate in the latter case (Proposition~\ref{p:rate}). (iii) The duality of Theorem~\ref{t:dual}, which brings the learning of controls into the framework of observability inequalities, where Carleman estimates are the natural tool \cite{b6,b9}; it rests on the factorization lemma of Douglas \cite{b4}. (iv) For a partial observation, we prove that the control can be learned at the parametric rate although the potential cannot be stably identified (Theorem~\ref{t:partial} and Corollary~\ref{c:partial}); the proof is a moment problem for real exponentials \cite{b5}, and the price of a small observation region is quantitative only. To our knowledge, these results are new for control problems. The local minimax framework follows \cite{b8,b22}. Classical references for the optimal control of parabolic equations are \cite{b13,b20}.

The paper is organized as follows. Section~\ref{s:setting} presents the setting. Section~\ref{s:learn} defines the learnability number and states the general results. Section~\ref{s:results} contains the results for actuators and for distributed controls. Section~\ref{s:proofs} contains the proofs. Section~\ref{s:num} is devoted to numerical tests. Section~\ref{s:concl} gives some remarks.

\section{Setting}\label{s:setting}

\subsection{The control problem}

Let $\Omega\subset\R^d$ be a bounded open set with smooth boundary $\Gamma$ and outward normal $\nu$, and let $T>0$. We denote by $(\cdot,\cdot)$ and $|\cdot|$ the inner product and the norm of $L^2(\Omega)$. Let $E$ be a Hilbert space and $B\in\cL(E,L^2(\Omega))$; the control space is $U=L^2(0,T;E)$, with norm $\|\cdot\|$ and inner product $\langle\cdot,\cdot\rangle$. Two cases are considered below: a distributed control, with $E=L^2(\omega)$ for an open set $\omega\subset\Omega$ and $B$ the extension by zero, and finitely many actuators, with $E=\R^{n_a}$ and $Bc=\sum_{i=1}^{n_a}c_ib_i$ for given profiles $b_i\in L^2(\Omega)$.

For a potential $a\in L^\infty(\Omega)$ and $v\in U$, the state $y=y(a,v)$ solves
\begin{equation}\label{e:state}
\partial_ty-\Delta y+a\,y=Bv\ \text{in }\Omega\times(0,T),\qquad \partial_\nu y=0\text{ on }\Gamma\times(0,T),\qquad y(0)=y_0,
\end{equation}
with $y_0\in L^2(\Omega)$. For $y_d\in L^2(\Omega)$ and $N>0$, the cost is
\begin{equation}\label{e:cost}
J(v,a)=\frac12|y(a,v)(T)-y_d|^2+\frac N2\|v\|^2 .
\end{equation}
We write $y(a,v)(T)-y_d=\Lambda_av+g_a$, where $\Lambda_a\in\cL(U,L^2(\Omega))$ is linear, and set $H_a=N\,\Id+\Lambda_a^*\Lambda_a\ge N\,\Id$. The functional $J(\cdot,a)$ has a unique minimizer $v_a=-H_a^{-1}\Lambda_a^*g_a$, and for every $v\in U$,
\begin{equation}\label{e:excess}
J(v,a)-J(v_a,a)=\frac12\langle H_a(v-v_a),v-v_a\rangle .
\end{equation}
Moreover $v_a=-\frac1NB^*p_a$, where $y_a=y(a,v_a)$ and $p_a$ solves the adjoint problem
\begin{equation}\label{e:adj}
-\partial_tp-\Delta p+a\,p=0\ \text{in }\Omega\times(0,T),\qquad \partial_\nu p=0\text{ on }\Gamma\times(0,T),\qquad p(T)=y_a(T)-y_d .
\end{equation}
These facts are classical \cite{b13,b20}; formula \eqref{e:excess} follows by expanding the quadratic functional $J(\cdot,a)$ around its minimizer.

\subsection{The unknown potential and the experiment}

The potential is $a=a_0+h$, where $a_0$ is a reference potential and $h$ is unknown. We fix $s>d/2$ and take $h$ in $X=H^s(\Omega)$, so that $X\subset L^\infty(\Omega)$ with continuous embedding. We denote by $B_X(a_0,r)$ the set of potentials $a$ with $\|a-a_0\|_X\le r$.

The data come from an experiment on the same system, with a known initial state $y^e_0\in L^2(\Omega)$ and a known source $f^e\in L^2(\Omega\times(0,T_e))$. Its state $y^e(a)$ solves $\partial_ty-\Delta y+ay=f^e$ in $\Omega\times(0,T_e)$, with $\partial_\nu y=0$ and $y(0)=y^e_0$. The state is observed on $\cO=\omega_o\times(t_1,T_e)$, where $\omega_o\subset\Omega$ is open and $0\le t_1<T_e$, with Gaussian white noise of level $\varepsilon>0$:
\begin{equation}\label{e:data}
Z=F(a)+\varepsilon\,\W,\qquad F(a)=y^e(a)_{|\cO}\in\cY=L^2(\cO).
\end{equation}
Here $\W$ is an isonormal Gaussian process on $\cY$: the data are the random variables $Z(w)=\langle F(a),w\rangle_\cY+\varepsilon\,\W(w)$, $w\in\cY$, where $\W(w)$ is centered Gaussian with variance $\|w\|^2_\cY$. This is the continuous version of a large number of measurements with independent noises; it is the standard model of statistical inverse problems \cite{b17}. We denote by $\PP_a$ and $\E_a$ the law and the expectation of the data.

\begin{definition}\label{d:policy}
A policy is a measurable map $u$ from the data to $U$. Its risk at $a$ is $\cR_\varepsilon(u,a)=\E_a\big[J(u(Z),a)-J(v_a,a)\big]\in[0,\infty]$.
\end{definition}

\subsection{Regularity and sensitivities}

\begin{lemma}\label{l:reg}
The maps $a\mapsto\Lambda_a$, $a\mapsto g_a$, $a\mapsto H_a$, $a\mapsto v_a$ and $a\mapsto F(a)$ are real analytic from $L^\infty(\Omega)$ into $\cL(U,L^2(\Omega))$, $L^2(\Omega)$, $\cL(U)$, $U$ and $\cY$. For $h\in L^\infty(\Omega)$,
\begin{equation}\label{e:deriv}
DF(a)h=z^e_{h|\cO},\qquad Dv_a\,h=-H_a^{-1}R_ah,\qquad R_ah=B^*q_h,
\end{equation}
where $z^e_h$ solves $\partial_tz-\Delta z+az=-h\,y^e(a)$ on $(0,T_e)$ with $z(0)=0$, and $(z_h,q_h)$ solve
\begin{align}
\partial_tz-\Delta z+az&=-h\,y_a\ \text{ in }\Omega\times(0,T),\qquad z(0)=0,\label{e:z}\\
-\partial_tq-\Delta q+aq&=-h\,p_a\ \text{ in }\Omega\times(0,T),\qquad q(T)=z(T),\label{e:q}
\end{align}
all with homogeneous Neumann conditions.
\end{lemma}

At the reference potential we set
\[
\DD=DF(a_0)\in\cL(X,\cY),\qquad K=H_{a_0}^{1/2}Dv_{a_0}=-H_{a_0}^{-1/2}R_{a_0}\in\cL(X,U).
\]
The operator $\DD$ is the linearized experiment: it says how the data change when the potential changes. The operator $K$ says how the optimal control changes, measured in the norm given by the excess cost: by \eqref{e:excess}, $J(v_{a_0+h},a_0)-J(v_{a_0},a_0)=\frac12\|Kh\|^2+O(\|h\|_X^3)$.

\section{The learnability number}\label{s:learn}

For a finite dimensional subspace $V\subset X$ on which $\DD$ is injective, with a basis $\varphi_1,\dots,\varphi_m$, let
\[
G_V=\big(\langle K\varphi_j,K\varphi_k\rangle\big)_{j,k},\qquad I_V=\big(\langle\DD\varphi_j,\DD\varphi_k\rangle_\cY\big)_{j,k},\qquad \cN_V=\tr\big(G_VI_V^{-1}\big).
\]
The number $\cN_V$ does not depend on the choice of the basis. It is the constant of the parametric problem in which the potential is known to lie in $a_0+V$: there, the local minimax excess cost is $\frac{\varepsilon^2}{2}\cN_V$ at first order (Proposition~\ref{p:param} below). The matrix $I_V$ is the Fisher information of the data, and $G_V$ is the price, in control performance, of an error on the parameter.

\begin{definition}\label{d:N}
The learnability number at $a_0$ is
\[
\cN(a_0)=\sup\big\{\cN_V:\ V\subset X\text{ finite dimensional, }\DD\text{ injective on }V\big\}\in[0,\infty]
\]
if $\ker\DD\subset\ker K$, and $\cN(a_0)=+\infty$ otherwise.
\end{definition}

The number $\cN(a_0)$ only depends on the operators $K$ and $\DD$, and not on the choice of the norm of $X$ among equivalent norms. If $\ker\DD\not\subset\ker K$, there is a perturbation of the potential that the experiment does not see at first order while the control does.

\begin{proposition}\label{p:factor}
Let $\cX,\cY,U$ be Hilbert spaces, $\DD\in\cL(\cX,\cY)$ and $K\in\cL(\cX,U)$, and define $\cN$ as in Definition~\ref{d:N}. Then $\cN<\infty$ if and only if there exists a Hilbert--Schmidt operator $L\in\cL(U,\cY)$ such that
\begin{equation}\label{e:factor}
Kh=L^*\DD h\qquad\text{for all }h\in\cX .
\end{equation}
In this case, $\cN=\min\|L\|_\HS^2$, where the minimum is taken over all such $L$, and it is attained by a unique operator $L_0$ whose range lies in the closure of $\DD\cX$.
\end{proposition}

Equation \eqref{e:factor} means that $K^*u=\DD^*Lu$ for every $u\in U$: the gradient of every component of the control must be in the range of the adjoint of the experiment, and in a Hilbert--Schmidt way. Note that \eqref{e:factor} does not involve the inner product of $\cX$; it can be checked with adjoints taken in $L^2(\Omega)$, as we do in Section~\ref{s:results}.

\begin{theorem}\label{t:main}
For every $a_0\in L^\infty(\Omega)$,
\begin{equation}\label{e:minimax}
\lim_{\varepsilon\to0}\varepsilon^{-2}\inf_u\sup_{a\in B_X(a_0,\varepsilon^{2/3})}\cR_\varepsilon(u,a)=\frac12\cN(a_0)\in[0,\infty],
\end{equation}
where the infimum is taken over all policies. If $\cN(a_0)<\infty$, let $L_0$ be given by Proposition~\ref{p:factor} and consider the one-step policy
\begin{equation}\label{e:onestep}
\hat u(Z)=v_{a_0}+H_{a_0}^{-1/2}L_0^*\big(Z-F(a_0)\big).
\end{equation}
There exists $C>0$ such that, for all $r\in(0,1]$ and $\varepsilon>0$,
\begin{equation}\label{e:upper}
\sup_{a\in B_X(a_0,r)}\cR_\varepsilon(\hat u,a)\le\frac12(1+Cr)\big(\varepsilon^2\cN(a_0)+Cr^4\big).
\end{equation}
\end{theorem}

The quantity $L_0^*(Z-F(a_0))$ is well defined because $L_0$ is Hilbert--Schmidt: $L_0^*\W$ is a Gaussian random variable in $U$ with covariance $L_0^*L_0$, which has finite trace. The policy \eqref{e:onestep} depends on $a_0$, as is usual in local minimax theory \cite{b22}; the lower bound in \eqref{e:minimax} holds for all policies, including those that use $a_0$.

Theorem~\ref{t:main} gives a dichotomy. If $\cN(a_0)<\infty$, the optimal control is learned at the parametric rate, with the exact constant $\frac12\cN(a_0)$. If $\cN(a_0)=\infty$, then $\varepsilon^{-2}\inf_u\sup_{B_X(a_0,\varepsilon^{2/3})}\cR_\varepsilon(u,a)\to\infty$: the ill-posedness of the inverse problem reaches the control. Theorem~\ref{t:main} does not give the rate in this case; Proposition~\ref{p:rate} gives it in an explicit model.

\subsection{Local minimax oracle versus implementable policy}

The one-step policy \eqref{e:onestep} is an oracle: it uses the reference potential $a_0$ and the operator $L_0$ computed at $a_0$. This is the standard situation in local minimax theory, where the lower bound is proved for parameters in a small ball around a fixed $a_0$, and the role of the upper bound is to show that the constant cannot be improved \cite{b22}. It does not tell how to learn the control when $a_0$ is unknown. Two routes are natural. The first is to replace $a_0$ by a preliminary estimate computed from a part of the data. This requires a preliminary estimate whose error, in the norm of $X$, is small compared to $\varepsilon^{1/2}$, so that the second order terms in the proof of Theorem~\ref{t:main} remain negligible; for ill-posed problems such an estimate is not available in general, and we do not claim it. The second is a sieve policy: estimate the potential by least squares in the span of the first $m$ eigenfunctions, without using $a_0$, and apply the corresponding optimal control. Section~\ref{s:sieve} shows numerically that this policy attains the constant $\frac12\cN_V$ of the sieve, with a negligible bias, for actuators and for distributed controls. A proof of this behavior, with $m$ depending on $\varepsilon$, is left open.

\begin{remark}\label{r:pot}
The same theory applies to the estimation of the potential itself in the norm of $L^2(\Omega)$, with $K$ replaced by the embedding $J$ of $X$ into $L^2(\Omega)$. If $J=L^*\DD$ with $L$ bounded, then $|h|\le\|L\|\,\|\DD h\|_\cY$, which is a Lipschitz stability estimate in $L^2(\Omega)$. In the model of Section~\ref{s:explicit} this estimate fails, so the potential cannot be estimated at the parametric rate in $L^2(\Omega)$, while the control with finitely many actuators can.
\end{remark}

\section{Learning and observability: a duality}\label{s:dual}

The Hilbert Uniqueness Method of Lions \cite{b12} states that the controllability of a linear system is equivalent to an observability inequality for its adjoint. We show that the learnability of an optimal control is equivalent to an observability inequality for the linearized experiment. We use the following lemma of Douglas \cite{b4}.

\begin{lemma}\label{l:douglas}
Let $\cH$, $\cH_1$, $\cH_2$ be Hilbert spaces, $A\in\cL(\cH_1,\cH)$ and $B\in\cL(\cH_2,\cH)$. Then $AA^*\le\lambda^2BB^*$ if and only if $A=BC$ for some $C\in\cL(\cH_1,\cH_2)$ with $\|C\|\le\lambda$.
\end{lemma}

\begin{theorem}[Duality between learning and observability]\label{t:dual}
We have
\begin{equation}\label{e:dual}
\cN(a_0)=\inf\Big\{\tr Q:\ Q\in\cL(\cY)\text{ nonnegative},\ \|Kh\|^2\le\langle Q\DD h,\DD h\rangle_\cY\text{ for all }h\in X\Big\},
\end{equation}
with $\inf\emptyset=+\infty$. When $\cN(a_0)<\infty$, the infimum is attained at $Q_0=L_0L_0^*$, with $L_0$ given by Proposition~\ref{p:factor}. In particular, if the optimal control is learnable at the parametric rate, the control-relevant observability inequality
\begin{equation}\label{e:obs}
\|Kh\|\le\cN(a_0)^{1/2}\,\|\DD h\|_\cY\qquad\text{for all }h\in X
\end{equation}
holds.
\end{theorem}

\begin{proof}
Let $\cN^*$ be the right-hand side of \eqref{e:dual}. If $\cN(a_0)<\infty$, then $Q_0=L_0L_0^*$ is nonnegative and trace class, $\tr Q_0=\|L_0\|_\HS^2=\cN(a_0)$, and $\|Kh\|^2=\|L_0^*\DD h\|^2=\langle Q_0\DD h,\DD h\rangle$. Hence $\cN^*\le\cN(a_0)$. Conversely, let $Q$ be admissible with $\tr Q<\infty$. The inequality reads $AA^*\le BB^*$ with $A=K^*$ and $B=\DD^*Q^{1/2}$, adjoints being taken in $X$. By Lemma~\ref{l:douglas}, $K^*=\DD^*Q^{1/2}C$ with $\|C\|\le1$. With $L=Q^{1/2}C$, \eqref{e:factor} holds and $\|L\|_\HS^2\le\|Q^{1/2}\|_\HS^2=\tr Q$. By Proposition~\ref{p:factor}, $\cN(a_0)\le\tr Q$, hence $\cN(a_0)\le\cN^*$. Finally $\|Kh\|=\|L_0^*\DD h\|\le\|L_0\|_\HS\|\DD h\|$, which is \eqref{e:obs}.
\end{proof}

In the Hilbert Uniqueness Method, controllability is equivalent to $\|\varphi\|\le C\|B^*\varphi\|$ for the adjoint states $\varphi$. Here, the left-hand side is the change of the optimal control, the right-hand side is the change of the data, and the weight must be trace class. The trace class condition is what distinguishes learnability at the parametric rate from stability: inequality \eqref{e:obs} corresponds to a bounded $L$ in \eqref{e:factor}, and is necessary but not sufficient. For a finite dimensional $V$ on which $\DD$ is injective, we denote by $\Lambda_V$ the largest solution of $\det(G_V-\lambda I_V)=0$, that is
\[
\Lambda_V=\sup_{h\in V,\ \DD h\ne0}\frac{\|Kh\|^2}{\|\DD h\|^2}\le\cN_V .
\]
If $\Lambda_V$ is unbounded when $V$ grows, \eqref{e:obs} fails and $\cN(a_0)=\infty$.

\begin{theorem}[Stability estimates give learnability]\label{t:carl}
Let $\mathcal Z$ be a Hilbert space and $J\in\cL(X,\mathcal Z)$. Assume that
\begin{enumerate}[label=(\roman*)]
\item $\|Jh\|_{\mathcal Z}\le C_s\|\DD h\|_\cY$ for all $h\in X$ (stability of the experiment in a weak norm);
\item $K=\bar KJ$ for a Hilbert--Schmidt operator $\bar K\in\cL(\mathcal Z,U)$ (Hilbert--Schmidt sensitivity of the control).
\end{enumerate}
Then $\cN(a_0)\le C_s^2\|\bar K\|_\HS^2$, and the optimal control is learnable at the parametric rate.
\end{theorem}

\begin{proof}
By (i), the map $T:\DD h\mapsto Jh$ is well defined on $\DD X$ and bounded by $C_s$; we extend it to the closure of $\DD X$ by continuity and by zero on the orthogonal complement. Then $K=\bar KT\DD$, so that \eqref{e:factor} holds with $L^*=\bar KT$, and $\|L\|_\HS\le C_s\|\bar K\|_\HS$. Proposition~\ref{p:factor} gives the bound.
\end{proof}

The two conditions separate the roles of the data and of the control: (i) concerns the experiment only and is of the type given by Carleman estimates for inverse problems \cite{b9}, and (ii) concerns the control problem only. The weaker the norm of $\mathcal Z$, the easier (i) and the harder (ii).

\section{Actuators and distributed controls}\label{s:results}

\subsection{Finitely many actuators}

\begin{assumption}\label{a:act}
\begin{enumerate}[label=(\roman*)]
\item The control acts through $n_a$ actuators: $E=\R^{n_a}$ and $Bc=\sum_ic_ib_i$, with $b_i\in H^2(\Omega)$ and $\partial_\nu b_i=0$ on $\Gamma$.
\item The experiment observes the whole domain: $\omega_o=\Omega$, and $y^e(a_0)\ge c_e>0$ on $\overline\Omega\times[t_1,T_e]$.
\item The functions $y_{a_0}$ and $p_{a_0}$ belong to the space $L^\infty(0,T;W^{2,\infty}(\Omega))$, and the function $y^e(a_0)$ belongs to $L^\infty(t_1,T_e;W^{2,\infty}(\Omega))$.
\end{enumerate}
\end{assumption}

The positivity in (ii) holds, by the maximum principle, if $y^e_0\ge c>0$ and $f^e\ge0$. Condition (iii) holds when $a_0$, $y_0$, $y_d$, $y^e_0$, $f^e$ and the $b_i$ are smooth and satisfy the compatibility conditions, by parabolic regularity \cite{b10}.

\begin{theorem}\label{t:act}
Under Assumption~\ref{a:act}, $\cN(a_0)<\infty$. More precisely,
\[
\cN(a_0)\le C\sum_{i=1}^{n_a}\int_0^T\|k_i(s)\|^2_{H^2(\Omega)}\,ds,
\]
where
\begin{equation}\label{e:ki}
k_i(s)=\int_0^Ty_{a_0}(t)\,S(T-t)S(T-s)b_i\,dt+\int_s^Tp_{a_0}(t)\,S(t-s)b_i\,dt,
\end{equation}
$S(t)$ is the semigroup generated by $\Delta-a_0$ with Neumann conditions, and $C$ depends on $c_e$, $t_1$, $T_e$, $N$ and the norms in Assumption~\ref{a:act}(iii). Consequently, the optimal control is learnable at the rate $\varepsilon^2$, with the exact constant $\frac12\cN(a_0)$ of Theorem~\ref{t:main}.
\end{theorem}

The bound shows where the finiteness comes from: each actuator contributes a time integral of a smooth function, and the number of actuators is finite. Nothing is assumed on the dimension of the unknown, which is an arbitrary function of $H^s(\Omega)$.

In the language of Section~\ref{s:dual}, the proof of Theorem~\ref{t:act} establishes the two conditions of Theorem~\ref{t:carl} with $\mathcal Z$ the dual of $H^2_\nu(\Omega)=\{f\in H^2(\Omega),\ \partial_\nu f=0\}$: Step 3 is the stability estimate (i), and Step 2 is the Hilbert--Schmidt sensitivity (ii).

The observation of the whole domain, Assumption~\ref{a:act}(ii), is used only in Step 3 of the proof, to invert the adjoint of the experiment on smooth functions: a source $w$ in $\Omega\times(t_1,T_e)$ is built so that the weighted time average $-\int y^e\psi\,dt$ is a prescribed function. With an observation on $\omega_o\ne\Omega$, the source must be supported in $\omega_o$, and this becomes a controllability problem for a weighted time average of the adjoint experiment. The numerical tests of Section~\ref{s:numpartial} indicate that this is not a technical point: with a partial observation, the learnability number becomes very large even for two actuators. A short full field window brings it back to a moderate value.

\begin{theorem}\label{t:window}
Assume (i) and (iii) of Assumption~\ref{a:act}. Let $0<\theta-\delta_0<\theta+\delta_0<T_e$, and assume that $y^e(a_0)\ge c_e>0$ on $\overline\Omega\times[\theta-\delta_0,\theta+\delta_0]$. If the observation set contains the window $\Omega\times(\theta-\delta,\theta+\delta)$ with $0<\delta\le\delta_0$, whatever the rest of the observation, then $\cN(a_0)\le C\delta^{-3}$, where $C$ does not depend on $\delta$.
\end{theorem}

For finitely many actuators, a short full field measurement of the experiment, such as one image of the whole domain over a short time, is therefore enough to learn the optimal control at the parametric rate. It plays the role of the observation at a fixed time in the whole domain that appears in the Lipschitz stability results of Imanuvilov and Yamamoto \cite{b9}. The bound $\delta^{-3}$ is probably not sharp; the tests of Section~\ref{s:numpartial} suggest $\delta^{-1}$. Without such a window, the role of the observation region is studied in Section~\ref{s:partial}.

\subsection{Partial observation: learnability without stable identification}\label{s:partial}

The numerical tests of Section~\ref{s:numpartial} show that, without a full field window, the learnability number becomes very large when the observation region is small. One may ask whether it is infinite. We show that it is not, in a model where all quantities can be analyzed. We take $d=1$, $\Omega=(0,\pi)$, and denote by $\psi_0=\pi^{-1/2}$ and $\psi_k(x)=(2/\pi)^{1/2}\cos kx$, $k\ge1$, the normalized eigenfunctions of the Neumann Laplacian, with eigenvalues $0$ and $k^2$, and by $h_k=(h,\psi_k)$ the coefficients of $h$.

\begin{assumption}\label{a:partial}
The reference potential $a_0=\alpha$, the data $y_0$ and $y_d$, and the initial state $y^e_0=c_e\ne0$ of the experiment are constant, $f^e=0$, and the control acts through one uniform actuator: $E=\R$ and $Bc=c$.
\end{assumption}

The observation set is $\cO=\omega_o\times(t_1,T_e)$, where $\omega_o\subset\Omega$ is any nonempty open set and $0\le t_1<T_e$. No full field window is assumed. We need a property of real exponentials in one variable.

\begin{lemma}\label{l:beta}
Let $0\le t_1<T_e$. There exists $\beta\in L^2(t_1,T_e)$ such that
\[
\int_{t_1}^{T_e}\beta(t)\,dt=0,\qquad\int_{t_1}^{T_e}\beta(t)e^{-k^2t}\,dt=0\ \ (k\ge1),\qquad\int_{t_1}^{T_e}t\,\beta(t)\,dt=1 .
\]
\end{lemma}

\begin{proof}
The family $\{1,t\}\cup\{e^{-k^2t}\}_{k\ge1}$ is the family $\{t^je^{-\lambda t}\}$ built on the sequence $\lambda_0=0$, with multiplicity two, and $\lambda_k=k^2$, $k\ge1$, which are simple. This sequence satisfies $\sum_{k\ge1}\lambda_k^{-1}<\infty$ and $\lambda_{k+1}-\lambda_k\ge1$. For such sequences there is a family in $L^2(0,T)$, for every $T>0$, which is biorthogonal to $\{t^je^{-\lambda_kt}\}$: this is due to Fattorini and Russell \cite{b5} for simple exponents, and to Ammar Khodja, Benabdallah, Gonz\'alez-Burgos and de Teresa \cite{b1} with multiplicities. We take for $\beta$ the element of this family on $(t_1,T_e)$ that is associated with $t$; the translation $t\mapsto t-t_1$ does not change the spans of $\{1,t\}$ and of each $e^{-k^2t}$.
\end{proof}

The proof of the biorthogonal family is constructive: the Laplace transform of $\beta$ is an entire function that vanishes at $\lambda=k^2$, $k\ge1$, and at $\lambda=0$ with a nonzero derivative, obtained as the product of $\lambda\prod_{k\ge1}(1-\lambda/k^2)$ and a multiplier of small exponential type. This is the same tool as in the moment method for the null controllability of one-dimensional parabolic equations.

\begin{theorem}\label{t:partial}
Under Assumption~\ref{a:partial}, let $\omega_o\subset\Omega$ be any nonempty open set and $0\le t_1<T_e$. Then $Kh=h_0\,K\psi_0$ for all $h\in X$, and $\cN(a_0)<\infty$. More precisely,
\begin{equation}\label{e:Npartial}
\cN(a_0)=\frac{\|K\psi_0\|^2}{D^2}\le\frac{\pi\,\|K\psi_0\|^2\,\|\gamma\|^2_{L^2(t_1,T_e)}}{c_e^2\,|\omega_o|},\qquad D=\inf\{\|\DD h\|_\cY:\ h\in X,\ h_0=1\}>0,
\end{equation}
where $\gamma(t)=e^{\alpha t}\beta(t)$ and $\beta$ is given by Lemma~\ref{l:beta}. Hence the optimal control is learnable at the parametric rate, with the exact constant $\frac12\cN(a_0)$ of Theorem~\ref{t:main}, for every observation region.
\end{theorem}

\begin{proof}
\emph{Step 1: the sensitivity of the control.} For $a=\alpha$ and constant data, the optimal state $y_{a_0}$, the adjoint state $p_{a_0}$ and the state of the experiment are constant in space, since the equations preserve constant functions. Let $z$ and $q$ be the sensitivities of the state and of the adjoint state in the direction $h$. They solve linear heat equations with Neumann conditions, with sources $-hy_{a_0}+B\,Dv_{a_0}h$ and $-hp_{a_0}$ and final value $q(T)=z(T)$. Integrating these equations over $\Omega$ shows that $\int_\Omega z$ and $\int_\Omega q$ depend on $h$ only through $\int_\Omega h=\pi^{1/2}h_0$. Since $B^*\varphi=\int_\Omega\varphi\,dx$ and the sensitivity of the control is $-\frac1NB^*q$, we get $Dv_{a_0}h=h_0\,Dv_{a_0}\psi_0$, hence $Kh=h_0K\psi_0$.

\emph{Step 2: the linearized experiment.} Let $y^e(a_0)(t)=c_ee^{-\alpha t}$. The sensitivity $w=\DD h$ solves $\partial_tw-\partial_{xx}w+\alpha w=-c_ee^{-\alpha t}h$ with $w(0)=0$, so that, on $\cO$,
\begin{equation}\label{e:Dh}
\DD h(x,t)=-c_ee^{-\alpha t}\Big(h_0\,t\,\psi_0+\sum_{k\ge1}h_k\frac{1-e^{-k^2t}}{k^2}\psi_k(x)\Big).
\end{equation}

\emph{Step 3: a factorization.} Let $g(x,t)=\mathbf 1_{\omega_o}(x)\gamma(t)$, which belongs to $\cY$. By \eqref{e:Dh} and Lemma~\ref{l:beta},
\[
\langle\DD h,g\rangle_\cY=-c_e\Big(h_0\Big(\int_{\omega_o}\psi_0\Big)\int_{t_1}^{T_e}t\beta\,dt+\sum_{k\ge1}\frac{h_k}{k^2}\Big(\int_{\omega_o}\psi_k\Big)\int_{t_1}^{T_e}(1-e^{-k^2t})\beta\,dt\Big)=-\frac{c_e|\omega_o|}{\pi^{1/2}}\,h_0 .
\]
Therefore $Kh=L^*\DD h$ with $L^*f=-\pi^{1/2}(c_e|\omega_o|)^{-1}\langle f,g\rangle_\cY\,K\psi_0$. This operator has rank one and $\|L\|_\HS^2=\pi\|K\psi_0\|^2\|g\|^2_\cY/(c_e^2|\omega_o|^2)$, with $\|g\|^2_\cY=|\omega_o|\,\|\gamma\|^2$. Proposition~\ref{p:factor} gives the upper bound in \eqref{e:Npartial}. It also gives $|h_0|\le C\|\DD h\|$, so $D>0$.

\emph{Step 4: the exact value.} The linear form $\ell(\DD h)=h_0$ is well defined and bounded on $\DD X$, with norm $1/D$; we extend it to the closure of $\DD X$ and denote by $g_0$ its Riesz representative, so that $\|g_0\|=1/D$. Every $L$ in \eqref{e:factor} satisfies $L^*f=\langle f,g_0\rangle K\psi_0$ on the closure of $\DD X$, and the minimal one vanishes on its orthogonal complement. Hence $\cN(a_0)=\|K\psi_0\|^2\|g_0\|^2=\|K\psi_0\|^2/D^2$.
\end{proof}

\begin{corollary}\label{c:partial}
Under the assumptions of Theorem~\ref{t:partial}, the operator $\DD$ is Hilbert--Schmidt, hence compact, from $L^2(\Omega)$ to $\cY$. In particular, there is no estimate $\|h\|_{L^2(\Omega)}\le C\|\DD h\|_\cY$: the identification of the potential is ill-posed, while the optimal control is learned at the rate $\varepsilon^2$ in excess cost.
\end{corollary}

\begin{proof}
By \eqref{e:Dh}, $\|\DD\psi_k\|_\cY\le Ck^{-2}$ for $k\ge1$, with $C$ independent of $k$. Hence $\sum_k\|\DD\psi_k\|^2<\infty$, and $\|\DD\psi_k\|\to0$ while $\|\psi_k\|=1$.
\end{proof}

Theorem~\ref{t:partial} shows that the observation region does not decide the finiteness of $\cN(a_0)$ by itself. What fails with a partial observation is the stable identification of the potential, not the learnability of the control: the control needs only the stable part of the information, here the mean of $h$, which is obtained from a moment problem in time. The price is quantitative. The function $\beta$ of Lemma~\ref{l:beta} is very large when $T_e-t_1$ is small, and $\cN(a_0)$ grows very fast when $\omega_o$ shrinks; see Section~\ref{s:numpartial}. The proof uses two features of this model: the control is sensitive to finitely many functionals of $h$, and the eigenvalues satisfy $\sum_k\lambda_k^{-1}<\infty$, which holds only in one space dimension. In higher dimensions, the moment method must be replaced by a null controllability argument with constraints, based on Carleman estimates \cite{b6}; we do not pursue this here.

\subsection{A distributed control: an explicit model}\label{s:explicit}

We now consider a model where everything can be computed. Let $0=\lambda_0<\lambda_1\le\lambda_2\le\dots$ be the eigenvalues of $-\Delta$ with Neumann conditions, with an orthonormal basis of eigenfunctions $(\psi_k)$ of $L^2(\Omega)$.

\begin{assumption}\label{a:explicit}
The reference potential is a constant $a_0=\alpha>0$; the data $y_0\equiv Y_0$, $y_d\equiv Y_d$ and $y^e_0\equiv Y^e_0\ne0$ are constants and $f^e=0$; the experiment observes the whole domain, $\omega_o=\Omega$. The control acts on the modes $\psi_k$, $k\in\mathcal K$, where $\mathcal K$ is a set of indices containing $0$: $E$ is the closed span of these modes and $B$ is the inclusion. The case $\mathcal K=\mathbb N$ is the distributed control in the whole domain.
\end{assumption}

Under Assumption~\ref{a:explicit}, the optimal state and adjoint state are constant in space. Indeed, the optimality system has a unique solution, and it is satisfied by $y_{a_0}(t)\equiv Y(t)$, $p_{a_0}(t)\equiv p(t)=Pe^{-\alpha(T-t)}$ and $v_{a_0}(t)\equiv-p(t)/N$, where
\begin{equation}\label{e:PY}
P=\frac{Y_0e^{-\alpha T}-Y_d}{1+\frac{1-e^{-2\alpha T}}{2\alpha N}},\qquad Y(t)=Y_0e^{-\alpha t}-\frac PN\int_0^te^{-\alpha(t-\tau)}e^{-\alpha(T-\tau)}d\tau .
\end{equation}
The experiment state is $Y^e(t)=Y^e_0e^{-\alpha t}$. For $\mu>0$, let $z^\mu$, $q^\mu$ and $z^{e,\mu}$ be the solutions of the scalar problems
\[
\dot z+\mu z=-Y,\ z(0)=0;\qquad -\dot q+\mu q=-p,\ q(T)=z^\mu(T);\qquad \dot z+\mu z=-Y^e,\ z(0)=0,
\]
on $(0,T)$, $(0,T)$ and $(0,T_e)$ respectively, and let $b^\mu(t)=e^{-\mu(T-t)}$. We set
\begin{equation}\label{e:kd}
\kappa^2(\mu)=\frac1N\Big(\|q^\mu\|^2-\frac{\langle b^\mu,q^\mu\rangle^2}{N+\|b^\mu\|^2}\Big),\qquad d^2(\mu)=\int_{t_1}^{T_e}|z^{e,\mu}(t)|^2dt,
\end{equation}
where $\|\cdot\|$ and $\langle\cdot,\cdot\rangle$ are those of $L^2(0,T)$.

\begin{theorem}\label{t:dist}
Under Assumption~\ref{a:explicit}, with $\mu_k=\lambda_k+\alpha$,
\begin{equation}\label{e:Nexplicit}
\cN(a_0)=\sum_{k\in\mathcal K}\frac{\kappa^2(\mu_k)}{d^2(\mu_k)},
\end{equation}
and
\begin{equation}\label{e:gamma}
\lim_{\mu\to\infty}\frac{\kappa^2(\mu)}{d^2(\mu)}=\gamma_\infty=\frac{\|p\|^2_{L^2(0,T)}}{N\,\|Y^e\|^2_{L^2(t_1,T_e)}} .
\end{equation}
Consequently:
\begin{enumerate}[label=(\alph*)]
\item if $\mathcal K$ is finite, $\cN(a_0)<\infty$ and the optimal control is learnable at the rate $\varepsilon^2$;
\item if $\mathcal K=\mathbb N$ (distributed control in the whole domain) and $Y_0e^{-\alpha T}\ne Y_d$, then $\cN(a_0)=\infty$, and by Theorem~\ref{t:main} no policy learns the optimal control at the rate $\varepsilon^2$.
\end{enumerate}
\end{theorem}

The condition $Y_0e^{-\alpha T}\ne Y_d$ means that the free evolution does not reach the target, that is $v_{a_0}\ne0$. Formula \eqref{e:gamma} has a clear meaning: every high mode of the potential costs the same amount $\gamma_\infty$, which is the energy of the adjoint state, divided by the control weight and by the energy of the experiment. The modes of the potential are seen by the data with an amplitude of order $\mu_k^{-1}$, and the distributed control feels them with an amplitude of the same order; the ratio does not decay.

\subsection{The rate when $\cN(a_0)=\infty$: the linearized explicit model}

To see how slow the learning becomes when $\cN(a_0)=\infty$, we consider the linearization of the explicit model at $a_0$. Writing $h=\sum_kh_k\psi_k$ and projecting the data on the orthonormal vectors $\DD\psi_k/d_k$, the linearized experiment is the Gaussian sequence model
\begin{equation}\label{e:seq}
Z_k=d_kh_k+\varepsilon\xi_k,\qquad k\ge0,
\end{equation}
with independent standard Gaussian $\xi_k$, where $d_k=d(\mu_k)$; the other directions of the data do not depend on $h$. By \eqref{e:excess}, the excess cost of a control $v$ is, at first order, $\frac12\|u-Kh\|^2$ with $u=H_{a_0}^{1/2}(v-v_{a_0})$. We consider potentials in the hyperrectangle $\Theta_\sigma=\{h:\ |h_k|\le A\mu_k^{-\sigma}\}$, where $\sigma>0$ measures the smoothness of the potentials (by Weyl's law, $\Theta_\sigma$ contains functions with all $H^r(\Omega)$-type norms finite for $r<2\sigma-d/2$), and the linearized minimax risk
\[
\cR^{\rm lin}(\varepsilon)=\inf_u\sup_{h\in\Theta_\sigma}\frac12\E\|u(Z)-Kh\|^2 .
\]

\begin{proposition}\label{p:rate}
Under Assumption~\ref{a:explicit}, let $\tau_k=A\mu_k^{-\sigma}$, $s_k=\varepsilon/d(\mu_k)$ and
\[
S(\varepsilon)=\frac12\sum_{k\in\mathcal K}\kappa^2(\mu_k)\frac{\tau_k^2s_k^2}{\tau_k^2+s_k^2} .
\]
Then $\frac45S(\varepsilon)\le\cR^{\rm lin}(\varepsilon)\le S(\varepsilon)$. If $\mathcal K$ is finite, $S(\varepsilon)\sim\frac{\varepsilon^2}2\cN(a_0)$. If $\mathcal K=\mathbb N$, $Y_0e^{-\alpha T}\ne Y_d$ and $2+2\sigma>d/2$, then there are constants $0<c\le C$ such that
\begin{equation}\label{e:rate}
c\,\varepsilon^{2-\frac d{2+2\sigma}}\le\cR^{\rm lin}(\varepsilon)\le C\,\varepsilon^{2-\frac d{2+2\sigma}}\qquad\text{for }0<\varepsilon\le1 .
\end{equation}
\end{proposition}

For example, with $\sigma=1$ the rate is $\varepsilon^{7/4}$ in one dimension and $\varepsilon^{3/2}$ in two dimensions: slower than $\varepsilon^2$, but much faster than the rate for the potential itself. Indeed, the same computation with $K$ replaced by the identity gives, for the estimation of the potential in $L^2(\Omega)$, the rate $\varepsilon^{(4\sigma-d)/(2+2\sigma)}$ when $4\sigma>d$, that is $\varepsilon^{3/4}$ for $d=1$ and $\sigma=1$. This quantifies the gap between controlling and identifying.

\section{Proofs}\label{s:proofs}

\subsection{Proof of Lemma~\ref{l:reg}}

Let $W(0,T)=\{y\in L^2(0,T;H^1(\Omega)),\ \partial_ty\in L^2(0,T;H^1(\Omega)')\}\subset C([0,T];L^2(\Omega))$, and let $\mathcal A_a\in\cL(W(0,T),L^2(0,T;H^1(\Omega)')\times L^2(\Omega))$ be the operator of the Neumann problem, $\mathcal A_ay=(\partial_ty-\Delta y+ay,\ y(0))$. It is an isomorphism for every $a\in L^\infty(\Omega)$ \cite{b13}, and $a\mapsto\mathcal A_a$ is affine and continuous. Since inversion is analytic on the open set of isomorphisms, $a\mapsto\mathcal A_a^{-1}$ is analytic. The maps of the lemma are obtained by composing $\mathcal A_a^{-1}$ with bounded linear maps (evaluation at $T$, restriction to $\cO$) and, for $v_a$, with the analytic map $a\mapsto H_a^{-1}$. Formula \eqref{e:deriv} for $DF$ follows by differentiating the experiment equation. For $Dv_a$, the gradient of $J(\cdot,a)$ is $\Gamma(v,a)=Nv+B^*p(a,v)$, where $p(a,v)$ solves \eqref{e:adj} with $y_a$ replaced by $y(a,v)$. Differentiating the state and adjoint equations at fixed $v$ gives $\partial_a\Gamma(v,a)h=B^*q$ with $(z,q)$ as in \eqref{e:z}--\eqref{e:q}. Differentiating $\Gamma(v_a,a)=0$, with $\partial_v\Gamma=H_a$, gives $Dv_ah=-H_a^{-1}R_ah$.
\qed

\subsection{The parametric lower bound}

Let $\varphi_1,\dots,\varphi_m\in X$ and $a_\theta=a_0+\sum_j\theta_j\varphi_j$ for $\theta\in\R^m$. We denote by $G(\theta)$ and $I(\theta)$ the matrices $\big(\langle H_{a_\theta}\partial_jv_{a_\theta},\partial_kv_{a_\theta}\rangle\big)$ and $\big(\langle\partial_jF(a_\theta),\partial_kF(a_\theta)\rangle_\cY\big)$, where $\partial_j$ is the derivative with respect to $\theta_j$. Note that $G(0)=G_V$ and $I(0)=I_V$ for $V=\operatorname{span}\{\varphi_j\}$. Let $\mathcal C_r=[-r,r]^m$.

\begin{proposition}\label{p:param}
There exist $C,r_0>0$, depending on the $\varphi_j$, such that for all $r\in(0,r_0]$, $\varepsilon>0$ and every policy $u$:
\begin{enumerate}[label=(\alph*)]
\item if $I(0)$ is invertible,
\[
\sup_{\theta\in\mathcal C_r}\cR_\varepsilon(u,a_\theta)\ge\frac{\varepsilon^2}2\tr\big(G(0)I(0)^{-1}\big)-C\varepsilon^2\Big(r+\frac{\varepsilon^2}{r^2}\Big);
\]
\item if $\eta\in\R^m$, $|\eta|=1$, satisfies $I(0)\eta=0$, that is $\sum_j\eta_j\partial_jF(a_0)=0$, and $\gamma=\eta^\top G(0)\eta>0$, then
\[
\sup_{\theta\in\mathcal C_r}\cR_\varepsilon(u,a_\theta)\ge\frac{\varepsilon^2}2\cdot\frac{(1-Cr)(\gamma-Cr)}{Cr^2+\pi^2\varepsilon^2r^{-2}} .
\]
\end{enumerate}
\end{proposition}

\begin{proof}
\emph{Step 1: a van Trees inequality.} By the Cameron--Martin theorem, the laws $\PP_{a_\theta}$ are mutually absolutely continuous, with density $f(\theta)=d\PP_{a_\theta}/d\PP_{a_0}$ of class $C^1$ in $\theta$, and the score in the direction $c\in\R^m$ under $\PP_{a_\theta}$ is $c\cdot\nabla_\theta\log f(\theta)=\varepsilon^{-1}\W\big(\sum_jc_j\partial_jF(a_\theta)\big)$. It is centered with variance $\varepsilon^{-2}c^\top I(\theta)c$. Let $\lambda$ be the probability density on $\mathcal C_r$ given by $\lambda(\theta)=\prod_j\frac1r\cos^2\big(\frac{\pi\theta_j}{2r}\big)$, which is of class $C^1$ and vanishes on $\partial\mathcal C_r$, with $\int\nabla\lambda\nabla\lambda^\top\lambda^{-1}d\theta=\frac{\pi^2}{r^2}\Id$. Let $\psi$ be a $C^1$ function of $\theta$ and $S$ a real square integrable function of the data. Integrating by parts in $\theta$ and using the Cauchy--Schwarz inequality, exactly as in the proof of the van Trees inequality \cite{b7}, we obtain for every $c\in\R^m$
\begin{equation}\label{e:vt}
\int_{\mathcal C_r}\E_{a_\theta}\big[(S-\psi(\theta))^2\big]\lambda(\theta)\,d\theta\ge\frac{\big(\int_{\mathcal C_r}\nabla\psi\cdot c\,\lambda\,d\theta\big)^2}{\varepsilon^{-2}c^\top\big(\bar I+\pi^2\varepsilon^2r^{-2}\Id\big)c},\qquad \bar I=\int_{\mathcal C_r}I(\theta)\lambda(\theta)\,d\theta .
\end{equation}

\emph{Step 2: reduction to scalar problems.} Let $H_0=H_{a_0}$. By Lemma~\ref{l:reg}, $H_{a_\theta}\ge(1-Cr)H_0$ on $\mathcal C_r$, since $H_0\ge N\Id$. Let $h_1,\dots,h_k$ be an orthonormal basis, for the inner product $\langle H_0\cdot,\cdot\rangle$, of the span of the $\partial_jv_{a_\theta}$ at $\theta=0$. By \eqref{e:excess} and the Bessel inequality, with $S_i=\langle H_0u(Z),h_i\rangle$ and $\psi_i(\theta)=\langle H_0v_{a_\theta},h_i\rangle$,
\[
\sup_{\mathcal C_r}\cR_\varepsilon(u,a_\theta)\ge\int_{\mathcal C_r}\cR_\varepsilon(u,a_\theta)\lambda\,d\theta\ge\frac{1-Cr}2\sum_{i=1}^k\int_{\mathcal C_r}\E_{a_\theta}\big[(S_i-\psi_i)^2\big]\lambda\,d\theta .
\]
Applying \eqref{e:vt} and maximizing over $c$, with $b_i=\int\nabla\psi_i\lambda\,d\theta$ and $M=\bar I+\pi^2\varepsilon^2r^{-2}\Id$, we get
\begin{equation}\label{e:low1}
\sup_{\mathcal C_r}\cR_\varepsilon(u,a_\theta)\ge\frac{\varepsilon^2(1-Cr)}2\tr\Big(M^{-1}\sum_ib_ib_i^\top\Big).
\end{equation}

Since the $h_i$ are orthonormal for $\langle H_0\cdot,\cdot\rangle$ and span the $\partial_jv_{a_\theta}$ at $\theta=0$, we have $\sum_i\nabla\psi_i(0)\nabla\psi_i(0)^\top=G(0)$, and by smoothness $\big|\sum_ib_ib_i^\top-G(0)\big|\le Cr$ and $\|\bar I-I(0)\|\le Cr$.

\emph{Step 3: case (a).} If $Cr\le\frac12\lambda_{\min}(I(0))$, then $M\ge\frac12I(0)$ and $\tr(M^{-1}\sum_ib_ib_i^\top)\ge\tr(M^{-1}G(0))-Cr$. Moreover $M\le I(0)+s\,\Id$ with $s=Cr+\pi^2\varepsilon^2r^{-2}$, so that $M^{-1}\ge I(0)^{-1}-sI(0)^{-2}$ and $\tr(M^{-1}G(0))\ge\tr(I(0)^{-1}G(0))-Cs$. Inserting these bounds in \eqref{e:low1} gives (a) for small $r$; for the other values of $r$ the right-hand side of (a) is negative if $C$ is large.

\emph{Step 4: case (b).} By the Cauchy--Schwarz inequality in the inner product defined by $M$, $b_i^\top M^{-1}b_i\ge(b_i\cdot\eta)^2/\eta^\top M\eta$, so that $\tr(M^{-1}\sum_ib_ib_i^\top)\ge(\gamma-Cr)/\eta^\top M\eta$. Since $\sum_j\eta_j\partial_jF(a_0)=0$, we have $\eta^\top I(\theta)\eta=|\sum_j\eta_j\partial_jF(a_\theta)|^2\le C|\theta|^2$, hence $\eta^\top\bar I\eta\le Cr^2$ and $\eta^\top M\eta\le Cr^2+\pi^2\varepsilon^2r^{-2}$. Inserting this in \eqref{e:low1} gives (b).
\end{proof}

\subsection{Proof of Proposition~\ref{p:factor}}

For a finite dimensional $V$ on which $\DD$ is injective, let $J_V$ be the inclusion of $V$, endowed with any inner product, into $\cX$, and $I_V=(\DD J_V)^*(\DD J_V)$. Then $\cN_V=\|KJ_VI_V^{-1/2}\|_\HS^2$, and $W_V=\DD J_VI_V^{-1/2}$ is an isometry from $V$ onto $\DD V$.

Assume \eqref{e:factor}. Then $\ker\DD\subset\ker K$, and $KJ_VI_V^{-1/2}=L^*W_V$, so that $\cN_V=\|L^*W_V\|_\HS^2=\sum_i\|L^*w_i\|^2\le\|L^*\|_\HS^2=\|L\|_\HS^2$, where $(w_i)$ is an orthonormal basis of $\DD V$. Hence $\cN\le\|L\|_\HS^2$.

Conversely, assume $\cN<\infty$; then $\ker\DD\subset\ker K$, and the map $M:\DD\cX\to U$, $M(\DD h)=Kh$, is well defined and linear. Every finite dimensional subspace $W$ of $\DD\cX$ is of the form $\DD V$ with $\DD$ injective on $V$, and $MW_V=KJ_VI_V^{-1/2}$, so that $\sum_i\|Mw_i\|^2=\cN_V\le\cN$ for every finite orthonormal family $(w_i)$ in $\DD\cX$. Taking one vector shows that $M$ is bounded, so it extends to the closure $\overline{\DD\cX}$. An orthonormal basis of $\overline{\DD\cX}$ can be approximated by finite orthonormal families in $\DD\cX$, hence the extension is Hilbert--Schmidt with $\|M\|_\HS^2\le\cN$. Let $L_0^*=MP$, where $P$ is the orthogonal projection onto $\overline{\DD\cX}$. Then $L_0$ is Hilbert--Schmidt, satisfies \eqref{e:factor}, and $\|L_0\|_\HS^2\le\cN$. With the first part, $\cN=\|L_0\|_\HS^2$. Any other $L$ satisfying \eqref{e:factor} coincides with $L_0^*$ on $\DD\cX$ after taking adjoints, hence $L^*=L_0^*+L^*(\Id-P)$ and $\|L\|_\HS\ge\|L_0\|_\HS$, with equality only if $L=L_0$.
\qed

\subsection{Proof of Theorem~\ref{t:main}}

\emph{Lower bound.} Let $r_\varepsilon=\varepsilon^{2/3}$. Suppose first that $\ker\DD\not\subset\ker K$, and let $\varphi\in X$ with $\DD\varphi=0$ and $K\varphi\ne0$. We apply Proposition~\ref{p:param}(b) with $m=1$, $\varphi_1=\varphi/\|\varphi\|_X$ and $r=r_\varepsilon$; the cube $\mathcal C_{r_\varepsilon}$ then lies in $B_X(a_0,r_\varepsilon)$. The denominator is of order $\varepsilon^{2/3}$, so the worst risk is at least $c\,\varepsilon^{4/3}$, and the left-hand side of \eqref{e:minimax} is infinite, as is $\cN(a_0)$.

Suppose now that $\ker\DD\subset\ker K$, and let $V$ be finite dimensional, with a basis $\varphi_1,\dots,\varphi_m$, such that $\DD$ is injective on $V$. With $\rho_\varepsilon=r_\varepsilon/\sum_j\|\varphi_j\|_X$, the set $\{a_\theta,\ \theta\in\mathcal C_{\rho_\varepsilon}\}$ lies in $B_X(a_0,r_\varepsilon)$. By Proposition~\ref{p:param}(a),
\[
\varepsilon^{-2}\inf_u\sup_{B_X(a_0,r_\varepsilon)}\cR_\varepsilon(u,a)\ge\frac12\cN_V-C_V\big(\rho_\varepsilon+\varepsilon^2\rho_\varepsilon^{-2}\big),
\]
and the last term tends to $0$. Taking the supremum over $V$ gives $\liminf\ge\frac12\cN(a_0)$, also when $\cN(a_0)=\infty$.

\emph{Upper bound.} Assume $\cN(a_0)<\infty$ and write $H_0=H_{a_0}$, $L=L_0$. Let $a=a_0+h$ with $\|h\|_X\le r\le1$. By Lemma~\ref{l:reg} and the embedding $X\subset L^\infty(\Omega)$,
\[
F(a)-F(a_0)=\DD h+\rho_F,\qquad v_a-v_{a_0}=Dv_{a_0}h+\rho_v=H_0^{-1/2}L^*\DD h+\rho_v,
\]
with $\|\rho_F\|_\cY+\|\rho_v\|\le Cr^2$; we used $Dv_{a_0}=H_0^{-1/2}K$ and \eqref{e:factor}. Hence
\[
H_0^{1/2}(\hat u-v_a)=L^*\rho_F-H_0^{1/2}\rho_v+\varepsilon L^*\W .
\]
The last term is centered and $\E\|L^*\W\|^2=\|L\|_\HS^2=\cN(a_0)$. Therefore $\E_a\|H_0^{1/2}(\hat u-v_a)\|^2\le\varepsilon^2\cN(a_0)+Cr^4$. Finally $H_a\le(1+Cr)H_0$, since $H_0\ge N\Id$, and \eqref{e:excess} gives \eqref{e:upper}. With $r=\varepsilon^{2/3}$ the right-hand side of \eqref{e:upper} is $\frac{\varepsilon^2}2\cN(a_0)+O(\varepsilon^{8/3})$, which gives the upper bound in \eqref{e:minimax}.
\qed

\subsection{Proof of Theorem~\ref{t:act}}

We write $y=y_{a_0}$, $p=p_{a_0}$, $y^e=y^e(a_0)$, $H_0=H_{a_0}$, and use adjoints in $L^2(\Omega)$; by the remark after Proposition~\ref{p:factor}, it is enough to find a Hilbert--Schmidt operator $L$ with $(Kh,u)_U=\langle\DD h,Lu\rangle_\cY$ for all $h\in X$ and $u\in U$.

\emph{Step 1: the adjoint of $R_{a_0}$.} For $g\in U$, let $\chi$ solve $\partial_t\chi-\Delta\chi+a_0\chi=Bg$, $\chi(0)=0$, and $\zeta$ solve $-\partial_t\zeta-\Delta\zeta+a_0\zeta=0$, $\zeta(T)=\chi(T)$, with Neumann conditions. Using \eqref{e:z}--\eqref{e:q} and integrating by parts in space and time, we find $\frac d{dt}\int_\Omega q\chi=\int_\Omega(hp\chi+q\,Bg)$ and $\frac d{dt}\int_\Omega z\zeta=-\int_\Omega hy\zeta$. Since $q(T)=z(T)$ and $\zeta(T)=\chi(T)$, this gives
\[
\langle R_{a_0}h,g\rangle=\int_0^T\!\!\int_\Omega q\,Bg=-\int_\Omega h\int_0^T\big(y\,\zeta+p\,\chi\big)\,dt\,dx .
\]
Hence $(Kh,u)=-\langle R_{a_0}h,H_0^{-1/2}u\rangle=(h,\mathcal Gu)$, where $\mathcal Gu=\int_0^T(y\zeta+p\chi)\,dt$ with $g=H_0^{-1/2}u$. Writing $\chi(t)=\sum_i\int_0^tS(t-s)b_ig_i(s)\,ds$ and $\zeta(t)=S(T-t)\chi(T)$, we obtain $\mathcal Gu=\sum_i\int_0^Tg_i(s)k_i(s)\,ds$ with $k_i$ given by \eqref{e:ki}.

\emph{Step 2: $\mathcal G$ is Hilbert--Schmidt into $H^2_\nu(\Omega)=\{f\in H^2(\Omega),\ \partial_\nu f=0\}$.} Since $b_i$ belongs to the domain $H^2_\nu(\Omega)$ of the Neumann operator, $\|S(t)b_i\|_{H^2}\le C\|b_i\|_{H^2}$. By Assumption~\ref{a:act}(iii), multiplication by $y(t)$ or $p(t)$ maps $H^2_\nu(\Omega)$ into itself with a bounded norm, since $\partial_\nu(y\varphi)=\varphi\partial_\nu y+y\partial_\nu\varphi=0$. Hence $k_i\in L^\infty(0,T;H^2_\nu(\Omega))$. An integral operator $g\mapsto\int_0^Tg(s)k(s)ds$ from $L^2(0,T)$ into a Hilbert space $\cH$ is Hilbert--Schmidt with norm $\|k\|_{L^2(0,T;\cH)}$. Therefore $\mathcal G$ is Hilbert--Schmidt from $U$ into $H^2_\nu(\Omega)$, with $\|\mathcal G\|_\HS^2\le N^{-1}\sum_i\int_0^T\|k_i\|^2_{H^2}ds$, since $\|H_0^{-1/2}\|\le N^{-1/2}$.

\emph{Step 3: inversion of the experiment adjoint on $H^2_\nu(\Omega)$.} For $w\in\cY$, let $\psi$ solve $-\partial_t\psi-\Delta\psi+a_0\psi=w$ on $\Omega\times(0,T_e)$, with $w$ extended by zero for $t<t_1$, $\psi(T_e)=0$ and Neumann conditions. As above, $\langle\DD h,w\rangle_\cY=-\int_\Omega h\int_0^{T_e}y^e\psi\,dt\,dx$. Let $\chi_0\in C^\infty_c(t_1,T_e)$ with $\chi_0\ge0$ and $\int\chi_0=1$, and $m(x)=\int_{t_1}^{T_e}y^e(x,t)\chi_0(t)\,dt$. By Assumption~\ref{a:act}(ii)--(iii), $m\ge c_e$, $m\in W^{2,\infty}(\Omega)$ and $\partial_\nu m=0$. Given $f\in H^2_\nu(\Omega)$, we set $\psi(x,t)=-\chi_0(t)f(x)/m(x)$ and
\[
w=-\partial_t\psi-\Delta\psi+a_0\psi=\chi_0'\frac fm+\chi_0\Big(\Delta\frac fm-a_0\frac fm\Big).
\]
Then $w$ vanishes outside $(t_1,T_e)$, $\psi(T_e)=0$, $\partial_\nu(f/m)=0$, and $\|w\|_\cY\le C\|f\|_{H^2}$. Moreover $-\int_0^{T_e}y^e\psi\,dt=f\,\frac{\int y^e\chi_0dt}m=f$. We denote this $w$ by $\mathcal Mf$; the map $\mathcal M:H^2_\nu(\Omega)\to\cY$ is linear and bounded, and $\langle\DD h,\mathcal Mf\rangle_\cY=(h,f)$ for all $h$.

\emph{Step 4: conclusion.} Let $L=\mathcal M\mathcal G$, which is Hilbert--Schmidt from $U$ into $\cY$ with $\|L\|_\HS\le\|\mathcal M\|\,\|\mathcal G\|_\HS$. For $h\in X$ and $u\in U$, $\langle\DD h,Lu\rangle_\cY=(h,\mathcal Gu)=(Kh,u)$, which is \eqref{e:factor}. Proposition~\ref{p:factor} gives $\cN(a_0)\le\|L\|_\HS^2$, which is the announced bound, and Theorem~\ref{t:main} gives the learnability at the rate $\varepsilon^2$.
\qed

\subsection{Proof of Theorem~\ref{t:window}}

We follow the proof of Theorem~\ref{t:act}, with a cut-off concentrated in the window. Let $\phi\in C^\infty_c(-1,1)$ with $\phi\ge0$ and $\int\phi=1$, and $\chi_\delta(t)=\delta^{-1}\phi((t-\theta)/\delta)$. Let $m_\delta(x)=\int y^e(x,t)\chi_\delta(t)\,dt$. Then $m_\delta\ge c_e$, $\partial_\nu m_\delta=0$, and $\|m_\delta\|_{W^{2,\infty}}$ is bounded uniformly in $\delta$. For $f\in H^2_\nu(\Omega)$, let $\psi=-\chi_\delta f/m_\delta$ and
\[
w=-\partial_t\psi-\Delta\psi+a_0\psi=\chi_\delta'\frac f{m_\delta}+\chi_\delta\Big(\Delta\frac f{m_\delta}-a_0\frac f{m_\delta}\Big).
\]
Then $w$ is supported in the window, hence in the observation set, $\psi(T_e)=0$, and as in Step 3 of the proof of Theorem~\ref{t:act}, $\langle\DD h,w\rangle_\cY=(h,f)$. Since $\|\chi_\delta'\|_{L^2}=\delta^{-3/2}\|\phi'\|_{L^2}$ and $\|\chi_\delta\|_{L^2}=\delta^{-1/2}\|\phi\|_{L^2}$,
\[
\|w\|_\cY\le C(\delta^{-3/2}+\delta^{-1/2})\|f\|_{H^2}\le C\delta^{-3/2}\|f\|_{H^2} .
\]
Hence condition (i) of Theorem~\ref{t:carl} holds with $\mathcal Z=H^2_\nu(\Omega)'$ and $C_s\le C\delta^{-3/2}$. Condition (ii) does not depend on the observation, and holds by Step 2 of the proof of Theorem~\ref{t:act}. Theorem~\ref{t:carl} gives $\cN(a_0)\le C\delta^{-3}$.
\qed

\subsection{Proof of Theorem~\ref{t:dist}}

\emph{Step 1: diagonal structure.} Let $h=\sum_kh_k\psi_k$. Since $y_{a_0}$, $p_{a_0}$ and $y^e(a_0)$ do not depend on $x$, the products $hy_{a_0}$, $hp_{a_0}$ and $hy^e$ have mode $k$ equal to $h_kY(t)$, $h_kp(t)$ and $h_kY^e(t)$. The sensitivity equations decouple: the mode $k$ of $z^e_h$, $z_h$ and $q_h$ is $h_kz^{e,\mu_k}$, $h_kz^{\mu_k}$ and $h_kq^{\mu_k}$. Hence $\DD\psi_k=z^{e,\mu_k}\psi_k$ on $\cO$, with $\|\DD\psi_k\|^2=d^2(\mu_k)$, and the vectors $\DD\psi_k$ are orthogonal. The control space is the orthogonal sum, over $k\in\mathcal K$, of the spaces $\{c(t)\psi_k\}\simeq L^2(0,T)$, and on each of them $\Lambda_{a_0}c\psi_k=\big(\int_0^Tb^{\mu_k}c\,dt\big)\psi_k$, so that $H_{a_0}$ acts as $N\Id+b^{\mu_k}\otimes b^{\mu_k}$. By the Sherman--Morrison formula, $(N\Id+b\otimes b)^{-1}=N^{-1}\big(\Id-\frac{b\otimes b}{N+\|b\|^2}\big)$. Hence $K\psi_k=0$ for $k\notin\mathcal K$, and for $k\in\mathcal K$ the vectors $K\psi_k$ are orthogonal with $\|K\psi_k\|^2=\langle H_{a_0}^{-1}q^{\mu_k}\psi_k,q^{\mu_k}\psi_k\rangle=\kappa^2(\mu_k)$.

\emph{Step 2: formula \eqref{e:Nexplicit}.} Since $y_{a_0}$, $p_{a_0}$ and $y^e(a_0)$ are bounded, $K$ and $\DD$ extend to bounded operators on $L^2(\Omega)$, so that identities between them can be checked on the basis $(\psi_k)$. Since $Y^e_0\ne0$, $z^{e,\mu}(t)\ne0$ for $t>0$, so $d(\mu_k)>0$ and $\DD$ is injective. For $V_n=\operatorname{span}\{\psi_k,\ k\le n\}$, $G_{V_n}$ and $I_{V_n}$ are diagonal and $\cN_{V_n}=\sum_{k\le n,\ k\in\mathcal K}\kappa^2(\mu_k)/d^2(\mu_k)$. Hence $\cN(a_0)$ is at least the series in \eqref{e:Nexplicit}. If the series is finite, the operator $L$ that maps $K\psi_k/\kappa(\mu_k)$ to $\frac{\kappa(\mu_k)}{d(\mu_k)}\DD\psi_k/d(\mu_k)$ for $k\in\mathcal K$ with $\kappa(\mu_k)\ne0$, and vanishes on the orthogonal complement, is Hilbert--Schmidt with $\|L\|_\HS^2$ equal to the series, and satisfies \eqref{e:factor}. Proposition~\ref{p:factor} gives the reverse inequality.

\emph{Step 3: the limit \eqref{e:gamma}.} We have $z^\mu(t)=-\int_0^te^{-\mu(t-\tau)}Y(\tau)\,d\tau$. Hence $|\mu z^\mu(t)|\le\sup|Y|$ and $\mu z^\mu(t)\to-Y(t)$ for every $t>0$, since $Y$ is continuous. In the same way
\[
q^\mu(t)=-\int_t^Te^{-\mu(\tau-t)}p(\tau)\,d\tau+e^{-\mu(T-t)}z^\mu(T),
\]
so $\mu q^\mu$ is bounded and $\mu q^\mu(t)\to-p(t)$ for $t<T$, and $\mu z^{e,\mu}\to-Y^e$ on $(0,T_e]$. By dominated convergence, $\mu^2\|q^\mu\|^2\to\|p\|^2$ and $\mu^2d^2(\mu)\to\|Y^e\|^2_{L^2(t_1,T_e)}$. Finally $\|b^\mu\|^2\le(2\mu)^{-1}$, so that $\mu^2\langle b^\mu,q^\mu\rangle^2\le\mu^2\|b^\mu\|^2\|q^\mu\|^2\to0$. Hence $\mu^2\kappa^2(\mu)\to\|p\|^2/N$, which gives \eqref{e:gamma}.

\emph{Step 4: conclusion.} If $\mathcal K$ is finite, the series is a finite sum. If $\mathcal K=\mathbb N$, the Neumann Laplacian has infinitely many eigenvalues, and $\mu_k\to\infty$. If $Y_0e^{-\alpha T}\ne Y_d$, then $P\ne0$ by \eqref{e:PY}, so $\gamma_\infty>0$ and the terms of the series do not tend to zero: $\cN(a_0)=\infty$.
\qed

\subsection{Proof of Proposition~\ref{p:rate}}

By Step 1 of the proof of Theorem~\ref{t:dist}, the vectors $e_k=K\psi_k/\kappa(\mu_k)$, $k\in\mathcal K$, are orthonormal in $U$ (we may discard the indices with $\kappa(\mu_k)=0$), and $Kh=\sum_k\kappa(\mu_k)h_ke_k$. For any $u\in U$, $\|u-Kh\|^2\ge\sum_k|\langle u,e_k\rangle-\kappa(\mu_k)h_k|^2$, with equality when $u$ lies in the span of the $e_k$. Hence the problem reduces to estimating each $\kappa(\mu_k)h_k$, with $|h_k|\le\tau_k$, from $Z_k/d_k=h_k+s_k\xi_k$, and since the class is a product and the observations are independent, the minimax risk is the sum of the one-dimensional minimax risks. For the bounded normal mean problem $|\vartheta|\le\tau$ with noise $s$, the minimax risk among linear estimators is $\tau^2s^2/(\tau^2+s^2)$, and the minimax risk among all estimators is at least $4/5$ of it \cite{b3}. This gives $\frac45S\le\cR^{\rm lin}\le S$.

If $\mathcal K$ is finite, $\tau_k^2s_k^2/(\tau_k^2+s_k^2)=s_k^2(1+o(1))$ and $S(\varepsilon)\sim\frac{\varepsilon^2}2\sum_k\kappa^2(\mu_k)/d^2(\mu_k)$. If $\mathcal K=\mathbb N$, the limits in Step 3 of the proof of Theorem~\ref{t:dist} show that $\mu^2\kappa^2(\mu)$ and $\mu^2d^2(\mu)$ have positive limits; since both functions are positive and continuous, they are bounded above and below by positive constants for $\mu\ge\alpha$. Hence each term of $S$ is comparable to $\min\big(\mu_k^{-2-2\sigma},\varepsilon^2\big)$. Let $\mu^*=\varepsilon^{-1/(1+\sigma)}$ and let $\mathcal N(M)$ be the number of $k$ with $\mu_k\le M$; by Weyl's law, $\mathcal N(M)$ is comparable to $M^{d/2}$ for large $M$. The terms with $\mu_k\le\mu^*$ contribute a quantity comparable to $\varepsilon^2(\mu^*)^{d/2}$, and the terms with $\mu_k>\mu^*$ a quantity comparable to $\int_{\mu^*}^\infty M^{-2-2\sigma}d\mathcal N(M)$, which is comparable to $(\mu^*)^{d/2-2-2\sigma}$ since $2+2\sigma>d/2$. Both are comparable to $\varepsilon^{2-d/(2+2\sigma)}$, which gives \eqref{e:rate}.
\qed

\section{Numerical tests}\label{s:num}

All computations use cell-centered finite differences with Neumann conditions in space and the implicit Euler scheme in time, on $\Omega=(0,\pi)$ or $\Omega=(0,\pi)^2$. The white noise is discretized as independent Gaussian errors on the space-time cells, scaled by the square root of the cell volume, so that the Fisher information is the discrete version of $\DD^*\DD$. In all tests $T=T_e=0.5$, $t_1=0$, the experiment starts from $y^e_0\equiv1$ with $f^e=0$ and observes the whole domain. The matrices $G_V$ and $I_V$ are computed with derivatives of the discrete model, for subspaces $V$ spanned by the first $m$ Neumann eigenfunctions $\cos(kx)$, or $\cos(jx_1)\cos(lx_2)$ in two dimensions, ordered by eigenvalue.

\subsection{The explicit model of Theorem~\ref{t:dist}}

\begin{figure}[!htbp]
\centering
\includegraphics[width=0.95\textwidth]{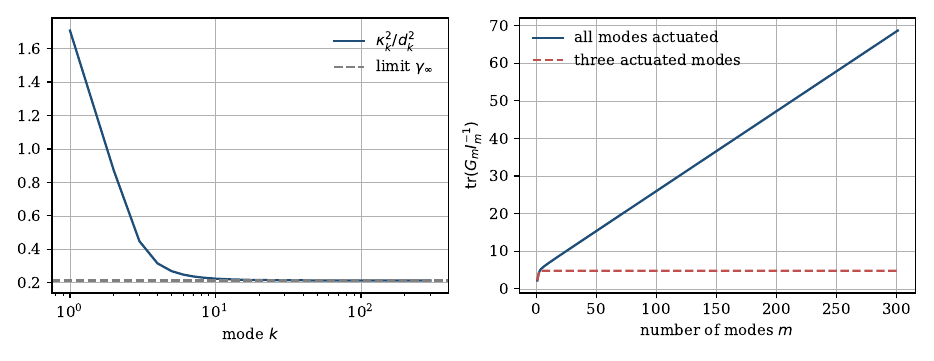}
\caption{Explicit model. Left: ratios $\kappa^2(\mu_k)/d^2(\mu_k)$ and their limit $\gamma_\infty$. Right: partial sums of \eqref{e:Nexplicit} for the distributed control and for three actuated modes.}\label{f:explicit}
\end{figure}

We take $\Omega=(0,\pi)$, so that $\lambda_k=k^2$, with $\alpha=1$, $Y_0=1$, $Y^e_0=1$, $Y_d=0$ and $N=0.1$. Formula \eqref{e:gamma} gives $\gamma_\infty=0.2125$. The ratios $\kappa^2(\mu_k)/d^2(\mu_k)$ computed from \eqref{e:kd} are 2.200, 1.709, 0.871, 0.448, 0.314 and 0.268 for $k=0,\dots,5$, and 0.21262 for $k=100$. Figure~\ref{f:explicit} shows that they converge to $\gamma_\infty$, and that the partial sums of \eqref{e:Nexplicit} grow linearly for the distributed control, reaching 68.7 with 301 modes, while with the three actuated modes $k=0,1,2$ the learnability number is $\cN(a_0)=4.780$.

To validate the formulas, we compared them with the finite difference model, with 60 cells, 60 time steps for the control problem and 120 for the experiment, for the parameters $N=0.01$ and $Y_d=0.5$. Table~\ref{t:valid} shows agreement within 2\% for the first six modes, and the computed matrices $G_V$ and $I_V$ are diagonal up to a relative error of $3\times10^{-8}$, as predicted by Step 1 of the proof.

\begin{table}[!htbp]
\centering
\begin{tabular}{ccccc}
\toprule
$k$ & $\kappa^2(\mu_k)$, formula & $\kappa^2$, finite differences & $d^2(\mu_k)$, formula & $d^2$, finite differences\\
\midrule
0 & $7.729\times10^{-2}$ & $7.598\times10^{-2}$ & $2.008\times10^{-2}$ & $2.013\times10^{-2}$\\
1 & $4.654\times10^{-2}$ & $4.562\times10^{-2}$ & $1.431\times10^{-2}$ & $1.430\times10^{-2}$\\
2 & $1.281\times10^{-2}$ & $1.260\times10^{-2}$ & $6.166\times10^{-3}$ & $6.136\times10^{-3}$\\
3 & $2.878\times10^{-3}$ & $2.861\times10^{-3}$ & $2.284\times10^{-3}$ & $2.275\times10^{-3}$\\
4 & $8.017\times10^{-4}$ & $7.959\times10^{-4}$ & $9.155\times10^{-4}$ & $9.149\times10^{-4}$\\
5 & $2.833\times10^{-4}$ & $2.779\times10^{-4}$ & $4.179\times10^{-4}$ & $4.195\times10^{-4}$\\
\bottomrule
\end{tabular}
\caption{Validation of the formulas of Theorem~\ref{t:dist} against the finite difference model.}\label{t:valid}
\end{table}

\subsection{A general one-dimensional test}\label{s:general}

\begin{figure}[!htbp]
\centering
\includegraphics[width=0.9\textwidth]{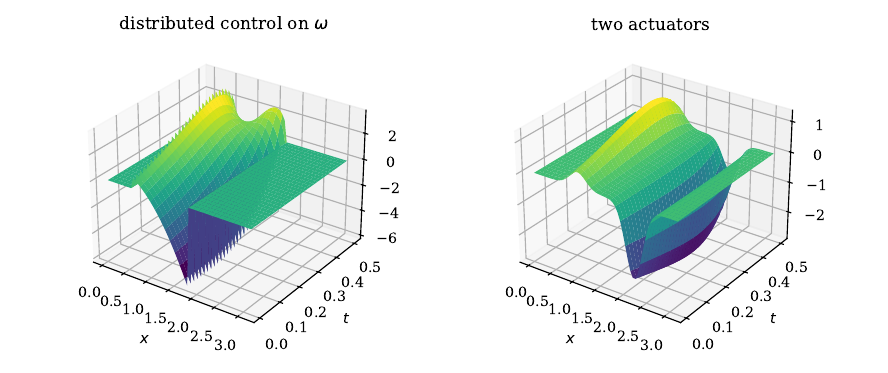}
\caption{Optimal controls $v_{a_0}(x,t)$ in the general one-dimensional test: distributed on $\omega$ (left) and two actuators (right).}\label{f:controls}
\end{figure}

\begin{figure}[!htbp]
\centering
\includegraphics[width=0.55\textwidth]{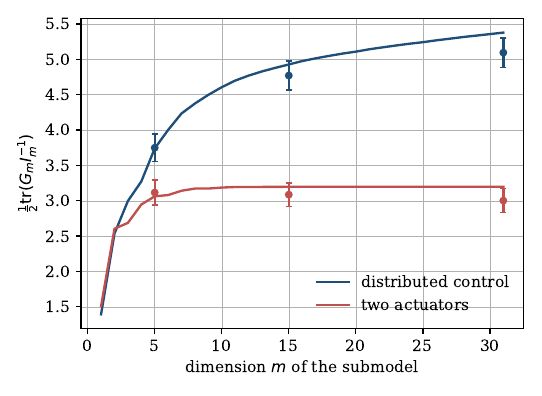}
\caption{General one-dimensional test: $\frac12\cN_V$ against the dimension of $V$, with the Monte Carlo values of Table~\ref{t:mc} for $\varepsilon=10^{-4}$.}\label{f:general}
\end{figure}

We now leave the explicit model and take $a_0(x)=1+0.5\cos x$, $y_0(x)=1+0.3\cos2x$, $y_d(x)=0.5+0.2\cos x$ and $N=0.01$. We compare a control distributed on $\omega=(0.6,1.8)$ with two actuators $b_i(x)=e^{-((x-c_i)/0.25)^2}$, $c_1=1$, $c_2=2.2$. Figure~\ref{f:controls} shows the two optimal controls. Figure~\ref{f:general} shows $\frac12\cN_V$ against the dimension $m$ of $V$. For the two actuators, it converges to 3.1972, with eight stable digits for $m\ge25$, as predicted by Theorem~\ref{t:act}. For the distributed control, it keeps increasing, from 3.74 for $m=5$ to 5.38 for $m=31$, which is the behavior predicted by Theorem~\ref{t:dist} in the explicit model.

We also checked the upper bound of Theorem~\ref{t:main}. For $m=5$, 15 and 31, we draw 1000 potentials $a=a_0+h$ with $h$ random in $V$ and $\|h\|_{L^\infty}=\varepsilon^{2/3}$, simulate the data, apply the one-step policy \eqref{e:onestep} associated with $V$ and compute the excess cost. Table~\ref{t:mc} shows that $\varepsilon^{-2}$ times the mean excess cost agrees with $\frac12\cN_V$ within 6\%, the size of the Monte Carlo error.

\begin{table}[!htbp]
\centering
\begin{tabular}{lcccc}
\toprule
control & $m$ & $\frac12\cN_V$ & $\varepsilon=10^{-3}$ & $\varepsilon=10^{-4}$\\
\midrule
distributed & 5 & 3.739 & $3.61\pm0.19$ & $3.75\pm0.19$\\
distributed & 15 & 4.928 & $4.95\pm0.21$ & $4.77\pm0.21$\\
distributed & 31 & 5.379 & $5.36\pm0.22$ & $5.10\pm0.21$\\
two actuators & 5 & 3.063 & $2.96\pm0.16$ & $3.12\pm0.18$\\
two actuators & 15 & 3.197 & $3.18\pm0.18$ & $3.09\pm0.17$\\
two actuators & 31 & 3.197 & $3.26\pm0.19$ & $3.00\pm0.17$\\
\bottomrule
\end{tabular}
\caption{Mean excess cost of the one-step policy, multiplied by $\varepsilon^{-2}$, over 1000 samples, with 95\% intervals, and predicted value $\frac12\cN_V$.}\label{t:mc}
\end{table}

\subsection{Partial observation}\label{s:numpartial}

\begin{figure}[!htbp]
\centering
\includegraphics[width=0.55\textwidth]{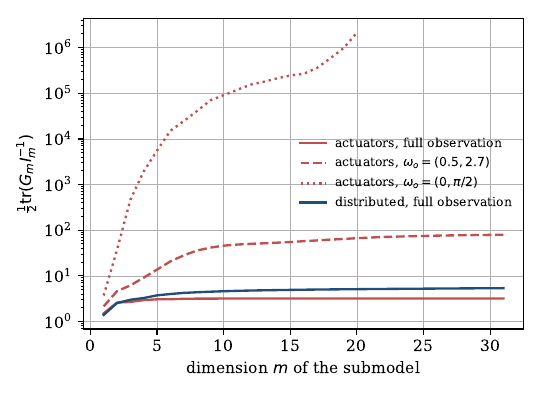}
\caption{General one-dimensional test with partial observation: $\frac12\cN_V$ against the dimension of $V$, in logarithmic scale.}\label{f:partial}
\end{figure}

We repeat the general one-dimensional test with an observation on a subinterval $\omega_o$ only. Figure~\ref{f:partial} shows $\frac12\cN_V$ for the two actuators with $\omega_o=\Omega$, $\omega_o=(0.5,2.7)$, which contains both actuators, and $\omega_o=(0,\pi/2)$, which contains only the first one. For $\omega_o=(0,\pi/2)$, the value grows from 460 for $m=3$ to $2.1\times10^6$ for $m=20$; beyond $m=20$ the matrix $I_V$ is too ill-conditioned for a reliable computation (condition number above $10^{13}$). For $\omega_o=(0.5,2.7)$, it grows from 6.2 for $m=3$ to 79.6 for $m=31$, and has not stabilized. With a partial observation, the learnability number is therefore very large even for finitely many actuators; we come back below to the question whether it is infinite.

\begin{figure}[!htbp]
\centering
\includegraphics[width=0.95\textwidth]{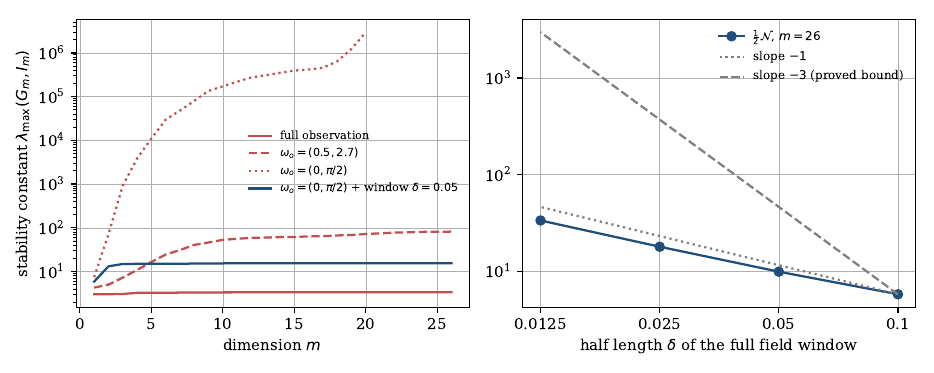}
\caption{Left: stability constant $\Lambda_V$ against the dimension of $V$. Right: $\frac12\cN_V$, $m=26$, against the half length $\delta$ of the full field window, with the proved slope $-3$ and the slope $-1$.}\label{f:stab}
\end{figure}

To test the duality of Section~\ref{s:dual}, we computed the stability constant $\Lambda_V$, with 160 time steps for the experiment, and added full field windows $\Omega\times(0.25-\delta,0.25+\delta)$ to the observation $\omega_o=(0,\pi/2)$. Table~\ref{t:obs} and Figure~\ref{f:stab} give the results. With the full observation, $\Lambda_V$ stabilizes at 3.34. With $\omega_o=(0,\pi/2)$, it grows from $1.1\times10^4$ for $m=5$ to $3.0\times10^6$ for $m=20$, so the constant in the control-relevant observability inequality \eqref{e:obs}, if it holds, is very large, which explains the size of $\cN_V$. With $\omega_o=(0.5,2.7)$, it grows more slowly, from 16.5 to 82 when $m$ goes from 5 to 26. When a window is added, both quantities stabilize for every $\delta$, as predicted by Theorem~\ref{t:window}, and $\frac12\cN(a_0)$ grows from 5.79 to 33.6 when $\delta$ goes from 0.1 to 0.0125, with local exponents $-0.78$, $-0.86$ and $-0.90$, close to $-1$.

\begin{table}[!htbp]
\centering
\begin{tabular}{lcccc}
\toprule
observation & $\frac12\cN_V$, $m=10$ & $\frac12\cN_V$, $m=20$ & $\Lambda_V$, $m=10$ & $\Lambda_V$, $m=20$\\
\midrule
full, $\omega_o=\Omega$ & 3.19 & 3.20 & 3.34 & 3.34\\
$\omega_o=(0.5,2.7)$ & 45.6 & 66.0 & 53.0 & 72.3\\
$\omega_o=(0,\pi/2)$ & $8.8\times10^4$ & $1.7\times10^6$ & $1.7\times10^5$ & $3.0\times10^6$\\
$\omega_o=(0,\pi/2)$, window $\delta=0.1$ & 5.76 & 5.79 & 7.88 & 7.91\\
$\omega_o=(0,\pi/2)$, window $\delta=0.05$ & 9.80 & 9.92 & 15.4 & 15.5\\
$\omega_o=(0,\pi/2)$, window $\delta=0.025$ & 17.6 & 18.0 & 30.0 & 30.4\\
$\omega_o=(0,\pi/2)$, window $\delta=0.0125$ & 32.9 & 33.5 & 58.6 & 59.3\\
\bottomrule
\end{tabular}
\caption{Two actuators: learnability number and stability constant for several observation sets.}\label{t:obs}
\end{table}

\begin{figure}[!htbp]
\centering
\includegraphics[width=0.55\textwidth]{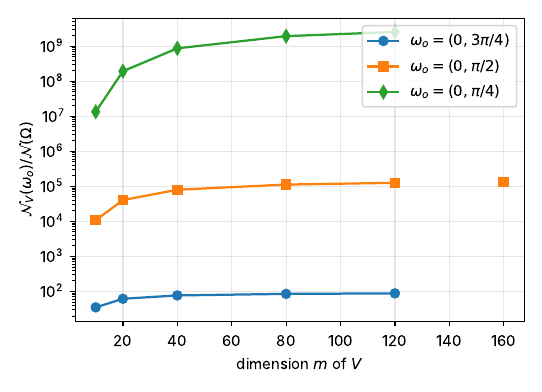}
\caption{Model of Theorem~\ref{t:partial}: ratio $\cN_V(\omega_o)/\cN(\Omega)$ against the dimension of $V$, in logarithmic scale.}\label{f:ratio}
\end{figure}

These values are large but they do not prove that $\cN(a_0)=\infty$: an increasing sequence $\cN_V$ may converge slowly to a large finite limit, and Theorem~\ref{t:partial} shows that this happens. We computed the exact ratio $\cN(a_0;\omega_o)/\cN(a_0;\Omega)=D_\Omega^2/D_{\omega_o}^2$ for the model of Theorem~\ref{t:partial}, with $\alpha=1$, $t_1=0$, $T_e=0.5$, using \eqref{e:Dh}, the first $m$ eigenfunctions, closed formulas for the time integrals, and computations with 150 significant digits, since the Gram matrices are extremely ill-conditioned; with 300 digits the values are unchanged. The ratio does not depend on the control problem. Table~\ref{t:ratio} and Figure~\ref{f:ratio} show that the ratio increases with $m$ and levels off, as predicted, and that its limit grows very fast when $\omega_o$ shrinks: about 90 for $\omega_o=(0,3\pi/4)$, about $1.4\times10^5$ for $(0,\pi/2)$ and above $2.5\times10^9$ for $(0,\pi/4)$. We expect the large values of the general test above to be of the same nature, but this is not proved for a nonconstant potential.

\begin{table}[!htbp]
\centering
\begin{tabular}{lcccccc}
\toprule
$\omega_o$ & $m=10$ & $m=20$ & $m=40$ & $m=80$ & $m=120$ & $m=160$\\
\midrule
$(0,3\pi/4)$ & 35.2 & 62.0 & 77.1 & 85.4 & 88.2 & --\\
$(0,\pi/2)$ & $1.08\times10^4$ & $4.07\times10^4$ & $8.00\times10^4$ & $1.13\times10^5$ & $1.26\times10^5$ & $1.33\times10^5$\\
$(0,\pi/4)$ & $1.34\times10^7$ & $1.93\times10^8$ & $8.69\times10^8$ & $1.94\times10^9$ & $2.55\times10^9$ & --\\
\bottomrule
\end{tabular}
\caption{Model of Theorem~\ref{t:partial}: ratio $\cN_V(\omega_o)/\cN(\Omega)$ for the first $m$ eigenfunctions.}\label{t:ratio}
\end{table}

For a practitioner, the conclusion is that a partial observation does not prevent learning the control at the parametric rate, but may multiply the required amount of data by a factor of $10^5$ or more, while a short full field window brings this factor back to a moderate value (Table~\ref{t:obs}).

\subsection{An implementable sieve policy}\label{s:sieve}

We now test a policy that does not use $a_0$. The true potential is $a=a_0+h$ with $h(x)=0.05\sum_{k\ge1}k^{-3}\cos(kx)$, which has infinitely many modes. The policy computes a least squares estimate of the whole potential in the span of the first $m$ eigenfunctions, starting from the constant potential 1, and applies the corresponding optimal control. Table~\ref{t:sieve} gives $\varepsilon^{-2}$ times the mean excess cost over 300 samples and the constant $\frac12\cN_V$ of the sieve at the true potential. They agree within the Monte Carlo error, and the bias due to the truncation, computed with noise free data, is below $10^{-6}\varepsilon^2$ in all cases. For the actuators, the constant does not change when $m$ goes from 10 to 20; for the distributed control it increases from 4.64 to 5.16.

\begin{table}[!htbp]
\centering
\begin{tabular}{lcccc}
\toprule
control & $m$ & $\frac12\cN_V$ & $\varepsilon=10^{-3}$ & $\varepsilon=10^{-4}$\\
\midrule
two actuators & 10 & 3.198 & $3.32\pm0.33$ & $2.88\pm0.30$\\
two actuators & 20 & 3.209 & $3.42\pm0.34$ & $3.38\pm0.35$\\
distributed & 10 & 4.637 & $4.53\pm0.38$ & $4.46\pm0.36$\\
distributed & 20 & 5.159 & $5.19\pm0.37$ & $5.29\pm0.40$\\
\bottomrule
\end{tabular}
\caption{Sieve least squares policy without knowledge of $a_0$: $\varepsilon^{-2}$ times the mean excess cost over 300 samples, with 95\% intervals.}\label{t:sieve}
\end{table}

\subsection{Two-dimensional test}

\begin{figure}[!htbp]
\centering
\includegraphics[width=0.55\textwidth]{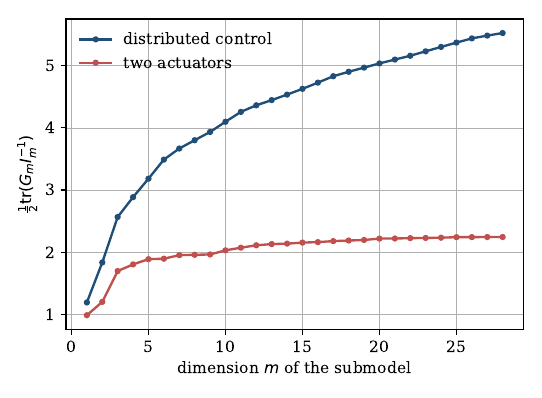}
\caption{Two-dimensional test: $\frac12\cN_V$ against the dimension of $V$.}\label{f:2d}
\end{figure}

\begin{figure}[!htbp]
\centering
\includegraphics[width=0.9\textwidth]{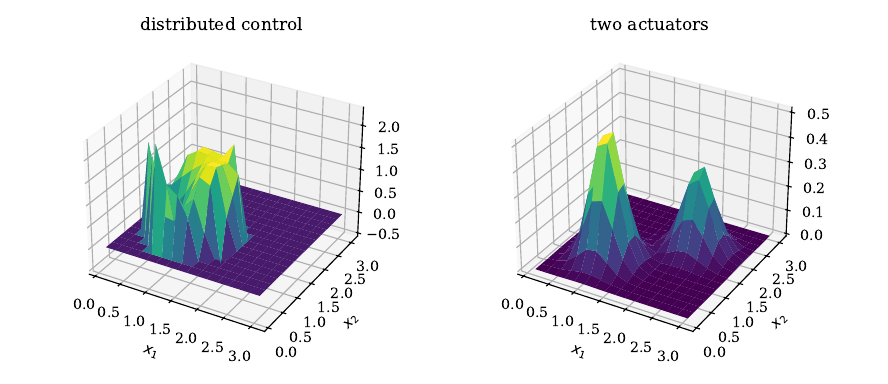}
\caption{Two-dimensional test: optimal controls at the last time step, distributed (left) and with two actuators (right).}\label{f:2dcontrols}
\end{figure}

We take $\Omega=(0,\pi)^2$ with $16\times16$ cells, 30 time steps for the control problem and 40 for the experiment, $a_0=1+0.5\cos x_1\cos x_2$, $y_0=1+0.3\cos2x_1$, $y_d=0.5+0.2\cos x_1\cos x_2$ and $N=0.01$. The distributed control acts on the disk of center $(1.2,1.2)$ and radius 0.8; the two actuators are Gaussian bumps centered at $(1,1)$ and $(2.2,2)$. Figure~\ref{f:2d} shows $\frac12\cN_V$ for the first 28 eigenfunctions. With the actuators it levels off at 2.245, with increments below $2\times10^{-3}$ at the end. With the distributed control it reaches 5.52 and still increases by about 0.04 per added function. Figure~\ref{f:2dcontrols} shows the two optimal controls at the last time step.

\subsection{Sensitivity to the control cost}

\begin{figure}[!htbp]
\centering
\includegraphics[width=0.55\textwidth]{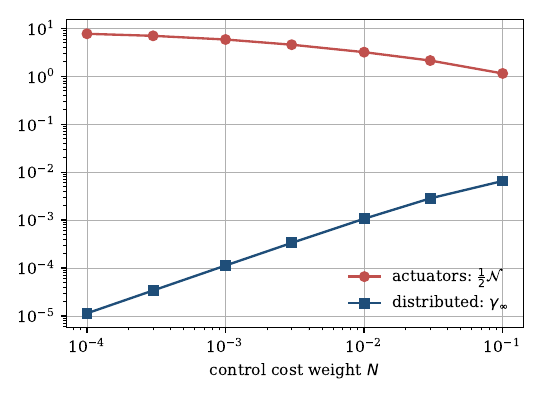}
\caption{Sensitivity to the weight $N$ of the control cost.}\label{f:sensN}
\end{figure}

Figure~\ref{f:sensN} shows, as a function of $N$, the learnability number of the two actuators of the general one-dimensional test, computed with 25 eigenfunctions, and the price per mode $\gamma_\infty$ of the distributed control in the explicit model with $Y_d=0.5$. When $N$ decreases from $10^{-1}$ to $10^{-4}$, $\frac12\cN(a_0)$ for the actuators increases from 1.15 to 7.73: a cheaper control needs more data. In the explicit model, $\gamma_\infty$ decreases from $6.6\times10^{-3}$ to $1.1\times10^{-5}$, because the adjoint state, which is $-N$ times the control, becomes small. For practitioners, the number of measurements needed for an excess cost $\delta$ is about $\frac{\varepsilon_1^2}{2\delta}\cN(a_0)$ for a noise level $\varepsilon_1$ per unit of measurement, when $\cN(a_0)$ is finite; with a distributed control no such rule holds, and the gain from additional data is slower.

\FloatBarrier

\section{Conclusion and remarks}\label{s:concl}

We have shown that the learnability of an optimal control from noisy data is governed by a single number $\cN(a_0)$, which gives the exact local minimax excess cost $\frac{\varepsilon^2}2\cN(a_0)$ when it is finite, and which is finite exactly when the sensitivity of the control factors through the experiment with a Hilbert--Schmidt operator. With finitely many actuators, the control is learned at the parametric rate although the potential is an unknown function; with a control distributed in the whole domain, in the explicit model, it is not.

We have also shown that learning a control is dual to observing it: $\cN(a_0)$ is the smallest trace of a weight for which an observability inequality holds for the linearized experiment. This brings the learning of controls into the framework of the Hilbert Uniqueness Method, where Carleman estimates are the natural tool, and it shows that a short full field window is enough for finitely many actuators. In a one-dimensional model, any observation region is enough, although the potential is then not stably identifiable: a small observation region raises the price of learning but does not change the rate. The main message is that identifiability is not the right criterion for learning a control: the relevant quantity is the information in the directions to which the control is sensitive. In the linearized explicit model, the rate for a distributed control is $\varepsilon^{2-d/(2+2\sigma)}$, between the parametric rate of the control with actuators and the much slower rate of the potential.

Several questions remain open. The first is the rate when $\cN(a_0)=\infty$ for the nonlinear problem and for general geometries. The second is the extension of Theorem~\ref{t:partial} to nonconstant potentials and to higher dimensions, with quantitative bounds in terms of the size of $\omega_o$, and the sharp dependence of $\cN(a_0)$ on the length of a full field window; Carleman estimates and controllability with constraints should be the tools. The third is a proof that an implementable policy, such as the sieve policy of Section~\ref{s:sieve}, attains the constant. These questions suggest the study of control-relevant statistical information for partial differential equations as a topic in its own right.

\end{document}